\documentclass[11pt]{amsart}
\usepackage[utf8]{inputenc}
\usepackage{amsmath,amssymb,amsthm,mathtools}
\usepackage{xcolor}
\usepackage[expansion=false]{microtype}
\usepackage{enumitem}
\DeclareRobustCommand{\S}{\ensuremath{\mathsection}}
\usepackage[margin=2.7cm]{geometry}
\usepackage[colorlinks=true,linkcolor=blue!50!black,citecolor=green!40!black,urlcolor=blue!50!black]{hyperref}

\newtheorem{theorem}{Theorem}[section]
\newtheorem{proposition}[theorem]{Proposition}
\newtheorem{lemma}[theorem]{Lemma}
\newtheorem{corollary}[theorem]{Corollary}
\newtheorem{maintheorem}{Theorem}

\theoremstyle{definition}
\newtheorem{definition}[theorem]{Definition}

\theoremstyle{remark}
\newtheorem{remark}[theorem]{Remark}
\newtheorem{example}[theorem]{Example}

\newcommand{\C}{\mathbb{C}}
\newcommand{\R}{\mathbb{R}}
\newcommand{\B}{\mathbb{B}}
\newcommand{\Pro}{\mathbb{P}}
\newcommand{\D}{\Delta}
\newcommand{\F}{\mathcal{F}}

\newcommand{\G}{\mathcal{G}}
\newcommand{\kob}{\kappa}
\newcommand{\ddc}{dd^{c}}
\newcommand{\ol}{\overline}
\newcommand{\pa}{\partial}
\DeclareMathOperator{\Aut}{Aut}
\DeclareMathOperator{\dist}{dist}

\title[Characterizing strongly linearly convex domains]{A biholomorphic characterization of\\ strongly linearly convex domains}
\author{Giorgio Patrizio}
\address{Dipartimento di Matematica e Informatica ``U. Dini'', Universit\`a di Firenze, Italy}

\begin{document}

\begin{abstract}
Let $M\subset\C^n$, $n\ge2$, be a bounded strongly pseudoconvex domain with smooth boundary. We prove that $M$ is biholomorphic to a smoothly bounded strongly linearly convex domain if and only if: every point of $M$ is the center of a Monge--Amp\`ere exhaustion; the Kobayashi indicatrices are strongly convex; and the extremal discs of the Monge--Amp\`ere foliations admit holomorphic left inverses whose fibers are simultaneously locally linearizable, which peak quadratically along the boundary circles of the discs, and such that the complex curves cut out by the fibers have closures meeting pairwise in at most one point. One center suffices, provided the fibers are tangent to every complex hyperplane at every point. The result extends to manifolds of circular type. Through the hyperplanes containing the fibers, we characterize the domains biholomorphic to complete circular domains and to the ball.
\end{abstract}

\maketitle

\section{Introduction}
Which bounded strongly pseudoconvex domains in $\C^n$ are biholomorphic to convex ones? Locally, a strongly pseudoconvex domain can be convexified by a biholomorphic change of coordinates near each boundary point, while this fails in general at weakly pseudoconvex points \cite{KN73}. Globally, Forn\ae ss \cite{For76} embedded every bounded strongly pseudoconvex domain with $C^2$ boundary properly into a strongly convex domain of higher dimension, and the target can even be a ball of sufficiently high dimension \cite{Low85,For86}, though in general not smoothly up to the boundary \cite{For86}. Without injectivity, proper maps exist into the ball of $\C^{n+1}$ \cite{Hak90}. For weakly pseudoconvex domains even this fails: Sibony \cite{Sib86} constructed a smoothly bounded weakly pseudoconvex domain in $\C^2$ that admits no proper holomorphic map into any convex domain, in any dimension. In the same dimension the question is of a different kind. Real convexity is preserved by affine maps but not by biholomorphisms, so it asks for a characterization in invariant terms.

Lempert's theory \cite{Lem81,Lem84} provides the natural invariants. On a smoothly bounded strongly convex domain the Kobayashi and Carath\'eodory distances coincide, any two points lie on a unique complex geodesic, each complex geodesic is a holomorphic retract, and the pluricomplex Green functions solve a homogeneous complex Monge--Amp\`ere equation whose leaves are these geodesics \cite{Lem81,Pat84}. Being biholomorphically invariant, they are the natural candidates for such a characterization.

Yet convexity is not what they detect: they hold on the larger class of strongly linearly convex domains, the bounded domains $D\subset\C^n$ with $C^2$ boundary on whose complex tangent spaces the Levi form dominates the absolute value of the complex bilinear Hessian of a defining function (Definition~\ref{def:slc}). Lempert's theory extends to this class \cite{Lem84,KW13}, which is its natural setting: the condition is invariant under projective, not only affine, maps, and it implies the $\C$-convexity of $D$ and that each complex tangent hyperplane meets $\ol D$ only at its point of contact (Lemma~\ref{lem:Cconvex}), the properties on which Lempert's retractions rest. Since Pflug and Zwonek \cite{PZ12} constructed strongly linearly convex domains that are not biholomorphic to any convex domain, a characterization through these invariants can at most recognize the domains biholomorphic to strongly linearly convex ones: this is the natural target of an invariant characterization.

A smoothly bounded strongly linearly convex domain is a \emph{manifold of circular type} \cite{Pat84,Pat85,PS10}. Every point $p$ is the center of a Monge--Amp\`ere exhaustion $\tau_p=\tanh^2k_D(p,\cdot)$, smooth up to the boundary, whose leaves are the complex geodesics through $p$. Every complex geodesic has a left inverse whose fibers are affine hyperplane sections, a \emph{Lempert left inverse} \cite{Zwo26}. Patrizio and Spiro asked \cite{PS10} whether the Monge--Amp\`ere structure alone characterizes these domains up to biholomorphism. In this paper we do not answer that question; we give instead a characterization in which the Monge--Amp\`ere conditions are complemented by a condition on holomorphic retractions onto the extremal discs.

More precisely, our characterization consists of three biholomorphically invariant conditions of the same nature as the conclusions of Lempert's theory. Let $M\subset\C^n$, $n\ge2$, be a bounded strongly pseudoconvex domain with $C^\infty$ boundary. We call $M$ \emph{realizable} if it is biholomorphic to a smoothly bounded strongly linearly convex domain of $\C^n$, and such a biholomorphism a \emph{realization} of $M$.
\begin{itemize}
\item[(Hp1)] Every point of $M$ is the center of a Monge--Amp\`ere exhaustion (Definition~\ref{def:center}).
\end{itemize}
Under (Hp1), the leaves of all the exhaustions form a family $\F$ of holomorphic discs $f:\ol\D\to\ol M$, smooth up to $\pa\D$, which are extremal discs for the Kobayashi metric at their centers and for the Lempert function from their centers \cite{Pat87}; through every point and in every direction there is one of them (\S\ref{subsec:MA}).
\begin{itemize}
\item[(Hp2)] The Kobayashi indicatrix of $M$ at every point is strongly convex.
\item[(Hp3)] $M$ admits a \emph{linear retraction system} (Definition~\ref{def:system}): a family $\{\rho_f\}_{f\in\F}$ of holomorphic maps $\rho_f:M\to\D$ such that
\begin{enumerate}[label=(L\arabic*),leftmargin=*]
\item \emph{(left inverses)} $\rho_f\circ f=\mathrm{id}_\D$, $\rho_{f\circ\phi}=\phi^{-1}\circ\rho_f$ for $\phi\in\Aut(\D)$; $\rho_f$ is a submersion with connected fibers, continuous on $\ol M$ and $C^2$ near $f(\pa\D)$;
\item \emph{(local linearity)} every point of $\ol M$ has a neighbourhood with holomorphic coordinates, smooth up to $\pa M$, in which all the fibers of all the $\rho_f$ are pieces of affine hyperplanes;
\item \emph{(quadratic peaking)} there are a neighbourhood $U_f$ of $f(\pa\D)$ in $\pa M$ and $c_f>0$ such that $1-|\rho_f|^2\ge c_f\dist(\cdot,f(\pa\D))^2$ on $U_f$, where $\dist$ is the Euclidean distance in $\C^n$ (equivalently, up to changing $c_f$, the distance of any Riemannian metric on $\ol M$);
\item \emph{(incidence)} the closures in $\ol M$ of two distinct \emph{lines} of the system meet in at most one point. A line is a connected component of the intersection of $n-1$ fibers whose tangent hyperplanes at a common point are linearly independent; for $n=2$, a fiber.
\end{enumerate}
\end{itemize}

\begin{maintheorem}\label{thm:main}
Let $M\subset\C^n$, $n\ge2$, be a bounded strongly pseudoconvex domain with $C^\infty$ boundary. Then $M$ is biholomorphic to a smoothly bounded strongly linearly convex domain if and only if $M$ satisfies \textup{(Hp1)}, \textup{(Hp2)} and \textup{(Hp3)}.
\end{maintheorem}

All three conditions are invariant under biholomorphisms, which extend to the closures by Fefferman's theorem (Lemma~\ref{lem:invariance}). Notice that none of them refers to an embedding or to a candidate map. (Hp1) and (Hp2) concern the pluricomplex Green functions and the Kobayashi metric. (Hp3) concerns holomorphic retractions onto the extremal discs, the objects of Lempert's theory, and its four parts have different characters:
\begin{itemize}
\item (L1) is the retraction property itself. Under (Hp1), the existence of left inverses is equivalent to the equality $\gamma_M=\kob_M$ of the Carath\'eodory and Kobayashi metrics (Proposition~\ref{prop:cara}), and the differential of any left inverse along its disc is fixed by the Kobayashi metric (Lemma~\ref{lem:leftinv-diff}). The other conditions concern a \emph{selection} among the Carath\'eodory extremal functions, which the metrics do not determine (Remark~\ref{rem:cara}).
\item (L2) is a local flatness condition on the family of fibers. In dimension two it can be expressed through the Tresse invariants; in higher dimension it is assumed here in its geometric form (Remark~\ref{rem:L2}).
\item (L3) is local near each boundary circle: it is the invariant form of non-degenerate peaking. The real Hessian of $1-|\rho_f|^2$ at a point of $f(\pa\D)$, computed on $\ol M$, depends on the coordinates, because the point is not critical. Its restriction to $\pa M$ has a critical circle, whose transversal Hessian is intrinsic, and (L3) says that this Hessian is non-degenerate (Remark~\ref{rem:hessian}). Global peaking, i.e.\ $|\rho_f|<1$ on $\pa M\setminus f(\pa\D)$ and the quadratic estimate on all of $\pa M$, is not assumed: it follows from the other conditions (Remark~\ref{rem:slc}).
\item (L4) is the only global incidence axiom; (L1) is also global, in that the retractions are defined on all of $M$. (L4) is an incidence property of complex curves cut out by fibers, and it plays a role similar to that of the uniqueness of complex geodesics in Lempert's theory. It is used to exclude self-contact of the boundary of the image (\S\ref{sec:criterion}).
\end{itemize}
Like (Hp1), (Hp3) asserts the existence of a structure. However, unlike the Monge--Amp\`ere exhaustions, the system is not unique: the ball carries linear retraction systems with different lines (Example~\ref{ex:shear}). Therefore the system is not determined by the Kobayashi geometry. In particular, Theorem~\ref{thm:main} does not answer the question whether (Hp1) and (Hp2) suffice for realizability: it reduces it to the existence of a linear retraction system (\S\ref{sec:manifolds}). On the other hand, as a consequence of the proof, it turns out that one center suffices:

\begin{maintheorem}\label{thm:onecenter}
Let $M\subset\C^n$, $n\ge2$, be a bounded strongly pseudoconvex domain with $C^\infty$ boundary and $p\in M$. Then $M$ is biholomorphic to a smoothly bounded strongly linearly convex domain if and only if $p$ is a center and the leaves $f_{p,v}$, $v\in\pa I_p$, have left inverses $\rho_v$ satisfying \textup{(L1)}--\textup{(L4)} \textup{(}with $\F$ replaced by the leaves of $p$\textup{)}, whose fibers are tangent to every complex hyperplane: through every $x\in M$ and tangent to every complex hyperplane of $T_xM$ there is a fiber. In this case $M$ satisfies \textup{(Hp1)} and \textup{(Hp2)}.
\end{maintheorem}

Let us briefly describe the strategy of the proof of Theorem~\ref{thm:main}, which involves three main steps.
\begin{enumerate}[label=(\arabic*)]
\item \emph{From retractions to a projective structure} (\S\ref{sec:system}). By (Hp2), through every point $x$ and tangent to every complex hyperplane of $T_xM$ there is exactly one fiber of the system (Proposition~\ref{prop:complete}). With (L2) and a local form of the fundamental theorem of projective geometry, the linearizing charts glue to a flat holomorphic projective structure on $\ol M$, whose developing map $G:\ol M\to\C\Pro^n$ maps fibers into hyperplanes and lines of the system into projective lines.
\item \emph{Boundary convexity} (\S\ref{sec:peaking}). By a peaking lemma, (L3) is equivalent to strong linear convexity of $G(\pa M)$ along $f(\pa\D)$ in local affine charts.
\item \emph{A realization criterion} (\S\S\ref{sec:margin}--\ref{sec:criterion}). Let $p$ be a center, and $G$ an immersion of $\ol M$ into $\C\Pro^n$ with strongly linearly convex boundary image and incidence of line closures. Then $G$ is injective and is a realization (Proposition~\ref{prop:criterion}). Along each leaf of $\tau_p$, the real Hessian of $\tau_p$ in the coordinates $G$, evaluated on holomorphic Jacobi fields and divided by $|\zeta|^2$, is a harmonic function; this goes back to \cite[\S5]{Pat84}. It is positive on the boundary, hence everywhere. Therefore all the level sets $S_p(r)=\{\tau_p=r^2\}$ have strongly linearly convex images, and $I_p$ is strongly convex. Injectivity on the sublevel sets $B_p(r)=\{\tau_p<r^2\}$ then propagates in $r$: at the first failure, the image of the open ball is an increasing union of $\C$-convex domains, and two projective lines through the double point produce two distinct lines through its two preimages, which (L4) forbids.
\end{enumerate}
Notice that step (3) is not a characterization by itself, since its hypothesis is a near-realization; it is, however, the analytic core of the proof.

The proof of Theorem~\ref{thm:onecenter} follows the same three steps with the single center $p$. In Theorem~\ref{thm:main}, (Hp2) is used only through Proposition~\ref{prop:complete}, to show that at every point the fibers are tangent to every complex hyperplane. In Theorem~\ref{thm:onecenter} this property is assumed, and it is all that the construction of the developing map requires (Proposition~\ref{prop:develop}); steps (2) and (3) use only the leaves of $p$. For necessity, one shows that in a strongly linearly convex domain every affine hyperplane section is a fiber of the Lempert left inverse of a leaf through $p$: if the hyperplane does not contain $p$, it is tangent to a level set of $\tau_p$ at the point where the restriction of $\tau_p$ is minimal.

In \S\ref{sec:rigidity} we address  rigidity phenomena. For a leaf $f$ of a center $p$, let $P_\zeta(f)$ be the complex tangent hyperplane at $f(\zeta)$ of the level set of $\tau_p$ through it (at $\zeta=0$, its limit); by Lemma~\ref{lem:leftinv-diff} it contains the tangent space of every fiber through $f(\zeta)$ of a left inverse of $f$. The hyperplanes $P_\zeta(f)$ form a \emph{pencil} if they contain a common $(n-2)$-plane, the \emph{vertex}, in $\C\Pro^n$.

\begin{maintheorem}\label{thm:projective}
Let $M\subset\C^n$ be a domain of circular type with center $p$, whose indicatrix $I_p\subset\C^n$ has strongly linearly convex boundary. If, for every leaf $f$ through $p$, the hyperplanes $P_\zeta(f)$ form a pencil, and the vertices lie in a hyperplane $\Pi$ with $\Pi\cap\ol M=\emptyset$, then $M=A(I_p)$ for a projective map $A$ with $A(0)=p$ and $dA_0=\mathrm{id}$.
\end{maintheorem}

If $\Pi$ is the hyperplane at infinity, the $P_\zeta(f)$ are parallel and $M=p+I_p$ (Theorem~\ref{thm:affine}). The proof is an induction on the $S^1$-weight of the circular representation, closed at each weight by the strong convexity of the indicatrix through an integral identity on its boundary. For a linear retraction system, Theorem~\ref{thm:projective} detects when its realization is a projective image of a complete circular domain (Corollary~\ref{cor:circ}); if the conditions hold at two centers, this gives the ball (Corollary~\ref{cor:ball}), in analogy with 
the known two-center rigidity results \cite{Pat84,AP92}.

In \S\ref{sec:manifolds} we show that Theorems~\ref{thm:main} and \ref{thm:onecenter} hold for manifolds of circular type (Theorem~\ref{thm:manifolds}), where the existence of an immersion into projective space now follows from (L2). There the smooth extension of a realization to the closure, provided in $\C^n$ by Fefferman's theorem, follows from the circular representations (Proposition~\ref{prop:circ-identity}).
We also discuss some natural questions that remain open. Among them, the conjecture of \cite{PS10}, with (Hp2) added, becomes equivalent to the existence of a linear retraction system under (Hp1) and (Hp2). It splits into a coherence problem (finding retractions whose fibers are flat in one structure and peak quadratically, given the averaged positivity supplied by (Hp2), Proposition~\ref{prop:mean}) and a complex Hadamard problem (whether (L4) is redundant). A purely metric variant asks whether (Hp3) can be replaced by $\gamma_M=\kob_M$.

\section{Preliminaries}\label{sec:prelim}
In this section we fix the notation and we recall the facts on strong linear convexity, on Monge--Amp\`ere exhaustions and on Lempert's theory that will be needed in the sequel.

\subsection{Strong linear convexity and \texorpdfstring{$\C$}{C}-convexity}
For $a\in\C^n$ and $\alpha\in(\C^n)^*$ we write $\langle a,\alpha\rangle=\alpha(a)$, and $(e_1,\dots,e_n)$ is the canonical basis of $\C^n$. For a $C^2$ map $F$ from an open set of $\C^n=\R^{2n}$ to $\R^m$ or $\C^m$, $D^2F_x$ denotes its second derivative at $x$, the symmetric $\R$-bilinear map
\[
D^2F_x(u,v)=\pa_s\pa_tF(x+su+tv)|_{s=t=0}\qquad(s,t\in\R).
\]
If $F$ is real valued, $D^2F_x(u,u)$ is the real Hessian. If $F$ is holomorphic, $D^2F_x$ is $\C$-bilinear, $D^2F_x(u,v)=\sum_{j,k}\pa_j\pa_kF(x)\,u_jv_k$, and $D^2F_x(w,w)=\frac{d^2}{dt^2}F(x+tw)|_{t=0}$ also for complex $t$. For holomorphic $F$ we also write $F'=dF$ and $F''=D^2F$. Let $S$ be a real $C^2$ hypersurface in an open set of $\C^n$, $y\in S$, and $r$ a local defining function. Put
\[
A_r(w,\bar w)=\sum_{j,k}\frac{\pa^2r}{\pa z_j\pa\bar z_k}(y)w_j\bar w_k,\qquad B_r(w,w)=\sum_{j,k}\frac{\pa^2r}{\pa z_j\pa z_k}(y)w_jw_k,
\]
the \emph{Levi form} and the \emph{complex bilinear Hessian}, and $H_y=\ker\pa r(y)$, the complex tangent space. Then
\begin{equation}\label{eq:taylor}
r(y+u)=2\,\mathrm{Re}\,\pa r(y)(u)+A_r(u,\bar u)+\mathrm{Re}\,B_r(u,u)+O(|u|^3),
\end{equation}
so the real Hessian is $D^2r(y)(u,u)=2A_r(u,\bar u)+2\mathrm{Re}\,B_r(u,u)$.

\begin{definition}\label{def:slc}
$S$ is \emph{strongly linearly convex at $y$} (with respect to $\{r<0\}$) if $|B_r(w,w)|<A_r(w,\bar w)$ for $0\ne w\in H_y$. A bounded domain $D\subset\C^n$ with $C^2$ boundary is \emph{strongly linearly convex} if $\pa D$ is strongly linearly convex at every point with respect to $D$. The \emph{boundary ratio} is $\beta(y)=\max\{|B_r(w,w)|/A_r(w,\bar w):0\ne w\in H_y\}$ (when $A_r>0$ on $H_y$).
\end{definition}
Notice that on $H_y$ the condition does not depend on $r$: replacing $r$ by $hr$, $h>0$, multiplies $A_r,B_r$ on $H_y$ by $h(y)$. Replacing $w$ by $e^{i\theta}w$ shows that it is equivalent to
\begin{equation}\label{eq:slc-hess}
D^2r(y)(w,w)>0\qquad(0\ne w\in H_y),
\end{equation}
or to $r(y+tw)\ge c|t|^2$ for $w\in H_y$, $|w|=1$ and $t\in\C$ small. A projective transformation $\Psi$ satisfies $D^2\Psi(w,w)\in\C\,d\Psi(w)$, because it maps complex lines to complex lines. Thus, if $r$ is a defining function near $\Psi(y)$, the Hessians of $r$ and of $r\circ\Psi$ on corresponding complex tangent vectors differ by a multiple of $\pa r(d\Psi w)=0$. Hence strong linear convexity, and the boundary ratio, of a hypersurface of $\C\Pro^n$ are well defined in affine charts.

An open set $\Omega\subset\C\Pro^n$ is \emph{$\C$-convex} if its intersection with every projective line is connected and simply connected (possibly empty). If $\Omega$ lies in an affine chart $\C^n$, this is the usual notion in $\C^n$, because a projective line either lies in the hyperplane at infinity or meets $\C^n$ in an affine line $\ell$, and then $L\cap\Omega=\ell\cap\Omega$.

\begin{lemma}\label{lem:Cconvex}
\begin{enumerate}[label=\textup{(\alph*)}]
\item A smoothly bounded strongly linearly convex domain of $\C^n$ is $\C$-convex.
\item An increasing union of $\C$-convex open sets is $\C$-convex.
\item Let $\Omega\subset\C\Pro^n$ be open and $\C$-convex, $o\in\pa\Omega$, and assume that near $o$, $\pa\Omega$ is a $C^2$ hypersurface, strongly linearly convex at $o$, with $\Omega$ on one side. Then the complex tangent hyperplane $H$ of $\pa\Omega$ at $o$ meets the \emph{closure} $\overline\Omega$ only at $o$: $H\cap\overline\Omega=\{o\}$. In particular $H\cap\Omega=\emptyset$.
\end{enumerate}
\end{lemma}
\begin{proof}
(a) Let $D=\{r<0\}$. By \eqref{eq:slc-hess}, strong linear convexity at every boundary point means that the real Hessian of $r$ is positive definite on the complex tangent spaces, i.e.\ $D$ is \emph{strictly $\C$-convex} in the sense of \cite[Def.~2.5.10]{APS04}. Since $D$ is an open connected proper subset of $\C\Pro^n$ with a $C^2$ defining function, it is $\C$-convex by \cite[Prop.~2.5.9]{APS04}. (See also \cite[Thm.~2.5.18]{APS04}, where, for bounded domains of $\C^n$, positive semi-definiteness is shown to be equivalent to $\C$-convexity.) (b) Line sections of the union are increasing unions of connected, simply connected open subsets of $L\cong\C\Pro^1$. (c) Suppose $o'\in H\cap\overline\Omega$, $o'\ne o$, and let $\lambda\subset H$ be the projective line through $o$ and $o'$. In an affine chart at $o$, with a local defining function $r$ of $\pa\Omega$, \eqref{eq:taylor} and strong linear convexity give $r(o+tw)\ge c|t|^2$ for $w$ a unit vector in the direction of $\lambda$ and $|t|$ small; so $\lambda\cap\overline\Omega\cap U=\{o\}$ for a neighbourhood $U$ of $o$, i.e.\ $o$ is an isolated point of $\lambda\cap\overline\Omega$. Take $a_k\to o$ and $b_k\to o'$ with $a_k,b_k\in\Omega$, and let $\lambda_k$ be the projective line through $a_k,b_k$; then $\lambda_k\to\lambda$. Each $K_k=\overline{\lambda_k\cap\Omega}$ is a continuum (the closure of a connected set) containing $a_k$ and $b_k$. Passing to a subsequence, $K_k$ converges in the Hausdorff sense to a continuum $K\subset\lambda\cap\overline\Omega$ containing $o$ and $o'$. Since $K$ is connected and contains $o'\ne o$, it contains points of $U\setminus\{o\}$, which contradicts the isolation of $o$ in $\lambda\cap\overline\Omega$. For bounded strictly $\C$-convex domains with $C^2$ boundary this is also observed in \cite[Rem.~2.5.11]{APS04}; here strong linear convexity is assumed only at $o$.
\end{proof}

\subsection{The Kobayashi metric}
We denote by $\kob_M(p;v)$ the Kobayashi--Royden metric, by $k_M$ the Kobayashi distance \cite{JP13}, and by $I_p=\{v:\kob_M(p;v)<1\}$ the indicatrix. We recall that a holomorphic disc $f:\D\to M$ is a \emph{complex geodesic} if $k_M(f(\zeta),f(\eta))=k_\D(\zeta,\eta)$.

\begin{lemma}\label{lem:gauss}
Let $I\subset\C^n$ be a strongly convex complete circular domain with Minkowski function $\kob$. For $v\in\pa I$ put $\Gamma(v)=\ker\pa\kob^2(v)$. Then $\Gamma(e^{i\varphi}v)=\Gamma(v)$, and $\Gamma$ induces a bijection from $\Pro(\C^n)$ onto the set of complex hyperplanes of $\C^n$. Moreover $D^2\kob^2(v)$ is positive definite if and only if it is positive on $\Gamma(v)\setminus\{0\}$.
\end{lemma}
\begin{proof}
By circularity, $\pa\kob^2(e^{i\varphi}v)=e^{-i\varphi}\pa\kob^2(v)$, which gives the first claim. Given a hyperplane $W=\ker\lambda$, let $v\in\pa I$ maximize $\mathrm{Re}\,\lambda$ on $\ol I$. The supporting real hyperplane $\{\mathrm{Re}\,\lambda=\mathrm{Re}\,\lambda(v)\}$ is the tangent hyperplane of $\pa I$ at $v$, so $\pa\kob^2(v)\in\R_{>0}\lambda$ and $\Gamma(v)=W$. If $\Gamma(v_1)=\Gamma(v_2)=\ker\lambda$, rotate $v_j$ so that $\pa\kob^2(v_j)\in\R_{>0}\lambda$. By convexity, both $v_j$ then maximize $\mathrm{Re}\,\lambda$ on $\ol I$, so $v_1=v_2$ by strict convexity. For the last claim, differentiate Euler's identity $d\kob^2(x)(x)=2\kob^2(x)$ and the circular invariance $d\kob^2(x)(ix)=0$ in a direction $h\in\Gamma(v)$: $D^2\kob^2(v)(v,h)=d\kob^2(v)(h)=0$ and $D^2\kob^2(v)(iv,h)=-d\kob^2(v)(ih)=0$. Therefore $D^2\kob^2(v)$ is block diagonal for $\C v\oplus\Gamma(v)$, and on $\C v$ it is $2|t|^2$.
\end{proof}

\subsection{Monge--Amp\`ere exhaustions}\label{subsec:MA}
\begin{definition}[\cite{Pat84,Pat85,PS10}]\label{def:center}
Let $M\subset\C^n$ be a bounded domain with $C^\infty$ boundary. A \emph{Monge--Amp\`ere exhaustion of $M$ centered at $p\in M$} is a continuous function $\tau:\ol M\to[0,1]$ such that $\tau^{-1}(0)=\{p\}$, $\tau\equiv1$ on $\pa M$, $\tau\in C^\infty(\ol M\setminus\{p\})$, $\tau(z)/|z-p|^2$ lifts to a smooth positive function on the blow-up of $\ol M$ at $p$, and on $\ol M\setminus\{p\}$
\[
\ddc\tau>0,\qquad\ddc\log\tau\ge0,\qquad(\ddc\log\tau)^n=0.
\]
Then $p$ is a \emph{center}; $M$ satisfies \textup{(Hp1)} if every point is a center.
\end{definition}

We shall use the following facts on a center $p$ with exhaustion $\tau=\tau_p$; for strongly convex domains they go back to Lempert \cite{Lem81} and \cite{Pat84}.
\begin{enumerate}[label=(F\arabic*),leftmargin=*]
\item\label{F:green} \emph{(Uniqueness.)} $\tau_p$ is unique, and $\frac12\log\tau_p$ is the pluricomplex Green function with pole at $p$. This follows from Demailly's uniqueness theorem for maximal plurisubharmonic functions with a logarithmic pole \cite{Dem87}, since $\frac12\log\tau_p$ is plurisubharmonic, maximal on $M\setminus\{p\}$, has a logarithmic pole at $p$ and boundary values $0$; see \cite{PS10}.
\item\label{F:ind} \emph{(Indicatrix.)} Let $\kob_p(v)^2=\lim_{\epsilon\to0}\tau_p(p+\epsilon v)/\epsilon^2$. The convergence $\tau_p(p+\epsilon h)/\epsilon^2\to\kob_p(h)^2$ holds in $C^\infty_{\rm loc}(\C^n\setminus\{0\})$, by the smoothness of $\tau_p/|z-p|^2$ on the blow-up, and $\kob_p$ is the Kobayashi--Royden metric of $M$ at $p$, so $I_p=\{\kob_p<1\}$ \cite[\S2.2]{PS20}.
\item\label{F:leaves} \emph{(Circular representation.)} There is a diffeomorphism $\Psi_p$ from the blow-up of $\ol{I_p}$ at $0$ onto the blow-up of $\ol M$ at $p$, the identity on the exceptional divisor, such that for $v\in\pa I_p$ the map $f_{p,v}(\zeta)=\Psi_p(\zeta v)$ is a holomorphic embedding of $\ol\D$, smooth up to $\pa\D$, with $f_{p,v}(0)=p$, $f_{p,v}'(0)=v$, $f_{p,v}(\pa\D)\subset\pa M$ and $\tau_p\circ f_{p,v}=|\zeta|^2$. Moreover $f_{p,e^{i\theta}v}(\zeta)=f_{p,v}(e^{i\theta}\zeta)$, the sets $f_{p,v}(\D)\setminus\{p\}$ are the leaves of the kernel foliation of $\ddc\log\tau_p$, and $v\mapsto f_{p,v}(\zeta)$ is a diffeomorphism of $\pa I_p$ onto $S_p(|\zeta|)=\{\tau_p=|\zeta|^2\}$ for $0<|\zeta|\le1$ \cite{Pat84,Pat85,PS10}.
\item\label{F:kob} \emph{(Extremality.)} Let $l_M(p,q)=\inf\{k_\D(0,\zeta):\ g:\D\to M\text{ holomorphic},\ g(0)=p,\ g(\zeta)=q\}$ be the Lempert function (the Kobayashi one-disc distance), so that $k_M\le l_M$. For every $v\in\pa I_p$, $f_{p,v}$ is the unique extremal disc for the Kobayashi--Royden metric at $(p,v)$. For every $\zeta\in\D\setminus\{0\}$ it is also the unique extremal disc for $l_M(p,f_{p,v}(\zeta))=k_\D(0,\zeta)$ \cite[Thm.~2.2]{Pat87}. Hence $\tau_p=\tanh^2l_M(p,\cdot)$. For convex domains $l_M=k_M$ by Lempert's theorem \cite{Lem81}, and the same holds for strongly linearly convex domains \cite{KW13}.
\end{enumerate}
The discs $f_{p,v}$ are the \emph{leaves} of $\tau_p$, and under (Hp1) we write $\F$ for the set of all leaves of all exhaustions together with their reparametrizations $f\circ\phi$, $\phi\in\Aut(\D)$; a disc $f\in\F$ is a leaf of $\tau_{f(0)}$. By \ref{F:leaves}, $d\tau_p\ne0$ on $\ol M\setminus\{p\}$, $\tau_p-1$ is a strictly plurisubharmonic defining function of $M$, the spheres $S_p(r)$, $0<r\le1$, are diffeomorphic to $S^{2n-1}$, and $\ol M$ is diffeomorphic to a closed ball. We write $B_p(r)=\{\tau_p<r^2\}$ and $S_p(r)=\{\tau_p=r^2\}$ for the sublevel and level sets of $\tau_p$. When the discs of $\F$ have holomorphic left inverses, they are the Kobayashi balls and spheres (Proposition~\ref{prop:cara}); we shall not use this.

We now show that, along each leaf, the $(1,0)$-differential of $\tau_p$ is, up to the factor $\bar\zeta$, a holomorphic family of covectors dual to the leaf:

\begin{lemma}\label{lem:dual}
For a center $p$ and $v\in\pa I_p$, let $f=f_{p,v}$. There is a holomorphic $\alpha_f:\D\to(\C^n)^*$, smooth on $\ol\D$, with $\pa\tau_p(f(\zeta))=\bar\zeta\,\alpha_f(\zeta)$ and $\langle f'(\zeta),\alpha_f(\zeta)\rangle=1$ on $\ol\D$, and $\alpha_f(0)=\pa\kob_p^2(v)$.
\end{lemma}
\begin{proof}
Let $u=\log\tau_p$ and $\beta(\zeta)=\pa u(f(\zeta))$. For $\zeta\ne0$, $\pa\beta_j/\pa\bar\zeta=\sum_ku_{z_j\bar z_k}(f)\ol{f_k'}=0$, since $f'$ spans the kernel of $\ddc u$ \ref{F:leaves}. Hence $\alpha_f=\zeta\beta=\pa\tau_p(f)/\bar\zeta$ is holomorphic on $\D\setminus\{0\}$, and bounded near $0$, hence holomorphic; it is smooth on $\ol\D\setminus\{0\}$. Differentiating $\tau_p(f(\zeta))=|\zeta|^2$ gives $\langle f',\alpha_f\rangle=1$. (For strongly pseudoconvex domains, this holomorphy of the dual, i.e.\ stationarity of the leaves in Lempert's sense, is observed in \cite[\S4]{Pat87}.) Write $\tau_p(p+w)=\kob_p^2(w)+|w|^2R(w)$. By Definition~\ref{def:center} and \ref{F:ind}, $R$ lifts to a smooth function on the blow-up at $p$ vanishing on the exceptional divisor, so $R(w)=O(|w|)$ and $dR(w)=O(1)$; hence $\pa\tau_p(p+w)=\pa\kob_p^2(w)+O(|w|^2)$. Since $\pa\kob_p^2(\lambda u)=\bar\lambda\,\pa\kob_p^2(u)$ and $f(\zeta)-p=\zeta v+O(\zeta^2)$, this gives $\pa\tau_p(f(\zeta))=\bar\zeta\,\pa\kob_p^2(v)+O(|\zeta|^2)$, so $\alpha_f(0)=\pa\kob_p^2(v)$.
\end{proof}

\begin{lemma}\label{lem:leftinv-diff}
Let $f$ be a leaf of $\tau_p$ and $\rho:M\to\D$ holomorphic with $\rho\circ f=\mathrm{id}_\D$. Then $\tau_p\ge|\rho|^2$ on $M$, and $d\rho(f(\zeta))=\alpha_f(\zeta)$ for $\zeta\in\D$, and for $|\zeta|=1$ if $\rho$ is $C^1$ near $f(\zeta)$ in $\ol M$.
\end{lemma}
\begin{proof}
$\log|\rho|$ is negative and plurisubharmonic with a logarithmic pole at $p$, so $\log|\rho|\le\frac12\log\tau_p$ by \ref{F:green}. Equality holds on $f(\D)$, where therefore $\pa\tau_p=\pa|\rho|^2=\bar\zeta\,d\rho$; conclude with Lemma~\ref{lem:dual} and continuity.
\end{proof}

\subsection{Lempert's theory}
The following facts on a smoothly bounded strongly linearly convex domain $D$ are due to Lempert \cite{Lem81,Lem84}; complete proofs for this class are in \cite{KW13}.
\begin{enumerate}[label=(S\arabic*),leftmargin=*]
\item\label{S:center} Every point is a center, with $\tau_p=\tanh^2k_D(p,\cdot)$, and the leaves are the complex geodesics through $p$ \cite{Lem84,Pat84,KW13}, \cite[\S2]{PS10}.
\item\label{S:retract} Every complex geodesic $f$ has a dual $\tilde f:\ol\D\to(\C^n)^*$, holomorphic and smooth up to $\pa\D$, with $\langle f',\tilde f\rangle=1$ and $\ker\tilde f(\theta)$ equal to the complex tangent space of $\pa D$ at $f(\theta)$ for $|\theta|=1$. The \emph{Lempert left inverse} $\rho_f$, defined by $\rho_f(z)=\lambda\iff\langle z-f(\lambda),\tilde f(\lambda)\rangle=0$, is holomorphic on $D$, extends continuously to $\ol D$, and $\rho_f\circ f=\mathrm{id}_\D$. Its fibers are the sections $D\cap(f(\lambda)+\ker\tilde f(\lambda))$ \cite{Lem84}, \cite[\S3]{KW13}.
\end{enumerate}

\subsection{Immersions and lines}
Let $\G(M)$ be the set of maps $G:\ol M\to\C\Pro^n$ of class $C^\infty$ on $\ol M$, holomorphic on $M$, with invertible real differential on $\ol M$. For $y\in\pa M$ and a small neighbourhood $U$ of $y$ in $\ol M$, $G(U\cap\pa M)$ is a smooth hypersurface with $G(U\cap M)$ on one side; $\beta_G(y)$ denotes its boundary ratio at $G(y)$, computed in an affine chart (well defined, by the remark after \eqref{eq:slc-hess}). A \emph{line of $G$} is a connected component of $G^{-1}(L)\cap M$, $L$ a projective line. It is a connected complex curve, closed and embedded in $M$.

\section{Linear retraction systems and projective structures}\label{sec:system}
In this section we introduce linear retraction systems and we show that, under (Hp1) and (Hp2), their fibers determine a flat holomorphic projective structure on $\ol M$. Its developing map will be the candidate realization.

\begin{definition}\label{def:system}
Let $M$ satisfy (Hp1). A \emph{linear retraction system} is a family $\{\rho_f\}_{f\in\F}$ of holomorphic maps $\rho_f:M\to\D$ satisfying (L1)--(L4) of the Introduction. Its \emph{fibers} are the sets $\rho_f^{-1}(\zeta)$, $f\in\F$, $\zeta\in\D$: connected, closed, smooth complex hypersurfaces of $M$. In (L2), a \emph{linearizing chart} is a pair $(U,\psi)$, $U$ open in $\ol M$, $\psi:U\to\C^n$ smooth with invertible differential, holomorphic on $U\cap M$, mapping every connected component of $F\cap U$, $F$ a fiber, into an affine hyperplane. A \emph{line} of the system is a connected component $C$ of $F_1\cap\dots\cap F_{n-1}$, where $F_1,\dots,F_{n-1}$ are fibers and, at some point $x\in C$, the hyperplanes $T_xF_j$ are linearly independent (for $n=2$: $C$ is a fiber). In (L3), $\dist$ is the Euclidean distance of $\C^n$. By Lemma~\ref{lem:bilip}, replacing it by the distance of any Riemannian metric on $\ol M$ changes only the constants $c_f$.
\end{definition}

\begin{lemma}\label{lem:bilip}
Let $X$ be a compact manifold with smooth boundary, embedded in some $\R^N$, and let $\Phi:X\to\R^{N'}$ be a $C^1$ map. Then $\Phi$ is Lipschitz for the Euclidean distances. In particular, a $C^\infty$ diffeomorphism $\Phi:\ol{M'}\to\ol M$ between closures of bounded domains with smooth boundary is bi-Lipschitz: there is $L\ge1$ with $L^{-1}|x-y|\le|\Phi(x)-\Phi(y)|\le L|x-y|$. The same comparison holds between the Euclidean distance on $\ol M$ and the distance of any Riemannian metric on $\ol M$.
\end{lemma}
\begin{proof}
Since $\pa X$ is smooth and $X$ is compact, $X$ is locally bi-Lipschitz equivalent to a closed half-ball. Hence there are $\delta>0$ and $A\ge1$ such that any $x,y\in X$ with $|x-y|<\delta$ are joined by a path in $X$ of length at most $A|x-y|$. Integrating $d\Phi$ along it gives $|\Phi(x)-\Phi(y)|\le A\sup_X\|d\Phi\|\,|x-y|$. If $|x-y|\ge\delta$, then $|\Phi(x)-\Phi(y)|\le\mathrm{diam}\,\Phi(X)\le\delta^{-1}\mathrm{diam}\,\Phi(X)\,|x-y|$. For a diffeomorphism, apply this to $\Phi$ and to $\Phi^{-1}$. The last statement follows in the same way: the Riemannian distance is bounded by $A\sup\|\cdot\|$ times the Euclidean one by the path argument, and conversely the Euclidean distance is bounded by a constant times the length of any path.
\end{proof}

By (L1) and Lemma~\ref{lem:leftinv-diff}, the fiber of $\rho_f$ through $f(\zeta)$ is tangent there to $\ker\alpha_f(\zeta)$: the first-order behaviour of the fibers along the discs is determined by $M$. What a linear retraction system adds is the second-order behaviour, (L2), the behaviour at the boundary circles, (L3), and the global incidence, (L4).

\begin{lemma}\label{lem:invariance}
\textup{(Hp1)}, \textup{(Hp2)} and \textup{(Hp3)} are invariant under biholomorphisms between bounded strongly pseudoconvex domains with $C^\infty$ boundary.
\end{lemma}
\begin{proof}
A biholomorphism $\phi:M'\to M$ extends to a $C^\infty$ diffeomorphism $\Phi:\ol{M'}\to\ol M$ \cite{Fef74}, which maps $\pa M'$ onto $\pa M$. Monge--Amp\`ere exhaustions pull back to Monge--Amp\`ere exhaustions and indicatrices correspond under $d\phi$. Hence the discs of $\F'$ are the maps $f'=\phi^{-1}\circ f$, $f\in\F$, and $\Phi(f'(\pa\D))=f(\pa\D)$. This gives the invariance of (Hp1) and (Hp2).

For (Hp3), put $\rho'_{f'}=\rho_f\circ\phi$. Then $\rho'_{f'}\circ f'=\rho_f\circ f=\mathrm{id}_\D$, the equivariance is preserved, $\rho'_{f'}$ is a submersion with connected fibers, and it is continuous on $\ol{M'}$ and $C^2$ near $f'(\pa\D)$ because $\Phi$ is smooth up to the boundary: this is (L1). If $(U,\psi)$ is a linearizing chart, then $(\Phi^{-1}(U),\psi\circ\Phi)$ is one: this is (L2). Fibers, lines and their closures correspond under $\Phi$: this is (L4). For (L3), let $U_f$ be as in (L3) for $\rho_f$; then $U'_{f'}=\Phi^{-1}(U_f)$ is a neighbourhood of $f'(\pa\D)$ in $\pa M'$. Let $L$ be a bi-Lipschitz constant for $\Phi$ (Lemma~\ref{lem:bilip}). Since $f(\pa\D)=\Phi(f'(\pa\D))$, we have $\dist(\Phi(x),f(\pa\D))\ge L^{-1}\dist(x,f'(\pa\D))$, hence
\[
1-|\rho'_{f'}(x)|^2=1-|\rho_f(\Phi(x))|^2\ge c_f\dist\bigl(\Phi(x),f(\pa\D)\bigr)^2\ge\frac{c_f}{L^2}\,\dist\bigl(x,f'(\pa\D)\bigr)^2
\]
for $x\in U'_{f'}$. So (L3) holds on $M'$ with constant $c_f/L^2$.
\end{proof}

Under (Hp1) and (Hp2), the fibers of left inverses satisfying (L1) and (L2) are tangent to every complex hyperplane at every point, exactly once:

\begin{proposition}\label{prop:complete}
Let $M$ satisfy \textup{(Hp1)} and \textup{(Hp2)} and let $\{\rho_f\}$ satisfy \textup{(L1)} and \textup{(L2)}. For every $x\in M$ and every complex hyperplane $W\subset T_xM$ there is exactly one fiber through $x$ tangent to $W$.
\end{proposition}
\begin{proof}
We first prove existence. By Lemma~\ref{lem:gauss} applied to $I_x$, there is $v\in\pa I_x$ with $\ker\pa\kob_x^2(v)=W$. For $f=f_{x,v}$, the fiber $\rho_f^{-1}(0)$ contains $x$ and is tangent to $\ker d\rho_f(x)=\ker\alpha_f(0)=W$ (Lemmas~\ref{lem:leftinv-diff} and \ref{lem:dual}). As for uniqueness, if $F,F'$ are fibers through $x$ tangent to $W$, then in a linearizing chart at $x$ both are mapped into the affine hyperplane through $\psi(x)$ with direction $d\psi(W)$, so they coincide near $x$. The set $S$ of points of $F$ near which $F$ and $F'$ coincide is open in $F$. It is closed in $F$: if $S\ni y_k\to y\in F$, then $y\in F'$, because $F'$, a connected component of a level set of $\rho_{f'}$, is closed in $M$; and $T_yF=\lim T_{y_k}F=\lim T_{y_k}F'=T_yF'$, since both are smooth hypersurfaces. The local argument above, with a linearizing chart at $y$, shows that $F$ and $F'$ coincide near $y$. Since $F$ is connected, $F\subset F'$, and by symmetry $F=F'$.
\end{proof}

A holomorphic immersion flattening all hyperplane directions is projective:

\begin{lemma}\label{lem:rigidity}
Let $V\subset\C^n$, $n\ge2$, be a connected open set and $\psi:V\to\C^n$ a holomorphic immersion. Suppose that for every $x\in V$ and every complex hyperplane $W$, $\psi$ maps a neighbourhood of $x$ in $(x+W)\cap V$ into an affine hyperplane. Then $\psi$ is the restriction of a projective transformation.
\end{lemma}
\begin{proof}
Fix $x\in V$. The image of $x+W$ near $x$ lies in $\psi(x)+d\psi_x(W)$. Intersecting over the hyperplanes $W$ containing a vector $w\ne0$, and using that $d\psi_x$ is invertible, we get $\psi(x+tw)\in\psi(x)+\C\,d\psi_x(w)$ for small $t\in\C$. Differentiating twice in $t$ at $t=0$ gives $D^2\psi_x(w,w)\in\C\,d\psi_x(w)$. Thus the symmetric $\C$-bilinear map $S_x=(d\psi_x)^{-1}\circ D^2\psi_x:\C^n\times\C^n\to\C^n$ satisfies $S_x(w,w)=\lambda_x(w)\,w$ for a scalar $\lambda_x(w)$.

We compute $S_x$ on the canonical basis. Put $\lambda_i=\lambda_x(e_i)$, so $S_x(e_i,e_i)=\lambda_ie_i$. For $i\ne j$ let $\lambda_\pm=\lambda_x(e_i\pm e_j)$. By bilinearity and symmetry,
\[
S_x(e_i,e_i)\pm2S_x(e_i,e_j)+S_x(e_j,e_j)=\lambda_\pm(e_i\pm e_j).
\]
Adding the two identities gives $2\lambda_ie_i+2\lambda_je_j=(\lambda_++\lambda_-)e_i+(\lambda_+-\lambda_-)e_j$, so $\lambda_++\lambda_-=2\lambda_i$ and $\lambda_+-\lambda_-=2\lambda_j$. Subtracting them gives $4S_x(e_i,e_j)=(\lambda_+-\lambda_-)e_i+(\lambda_++\lambda_-)e_j=2\lambda_je_i+2\lambda_ie_j$. Hence, with $a_i=\frac12\lambda_i$,
\[
S_x(e_i,e_j)=a_j\,e_i+a_i\,e_j\qquad\text{for all }i,j,
\]
the case $i=j$ being $S_x(e_i,e_i)=2a_ie_i$. Each $a_i(x)$ is one half of the $i$-th component of $S_x(e_i,e_i)$, and $S_x$ depends holomorphically on $x$, so the $a_i$ are holomorphic on $V$. Applying $d\psi_x$, and writing $\psi=(\psi^1,\dots,\psi^n)$ and $\pa_i=\pa/\pa z_i$, this reads
\[
\pa_i\pa_j\psi=a_i\,\pa_j\psi+a_j\,\pa_i\psi .
\]
Expanding $\pa_k(\pa_i\pa_j\psi)=\pa_i(\pa_k\pa_j\psi)$ by this formula gives
\[
0=(\pa_ka_i-\pa_ia_k)\pa_j\psi+(a_ia_j-\pa_ia_j)\pa_k\psi+(\pa_ka_j-a_ka_j)\pa_i\psi .
\]
Since the $\pa_l\psi$ are linearly independent, taking $i\ne k$ and $j=i$, resp.\ $j=k$, and comparing coefficients gives $\pa_ia_i=a_i^2$, $\pa_ka_k=a_k^2$ and the linear system $2\pa_ka_i-\pa_ia_k=a_ia_k$, $\pa_ka_i-2\pa_ia_k=-a_ia_k$, whose solution is $\pa_ka_i=\pa_ia_k=a_ia_k$. Hence $\pa_ia_j=a_ia_j$ for all $i,j$. In particular the holomorphic $1$-form $a=\sum a_i\,dz_i$ is closed, since $da=\sum_{i,j}\pa_ia_j\,dz_i\wedge dz_j=0$ by the symmetry of $\pa_ia_j$. On a ball in $V$ the function $h=\exp(-\int a)$ is then nowhere vanishing with $\pa_ih=-a_ih$. Then $\pa_i\pa_jh=-(\pa_ja_i)h+a_ia_jh=0$, so $h$ is affine, and
\[
\pa_i\pa_j(h\psi^k)=\pa_ih\,\pa_j\psi^k+\pa_jh\,\pa_i\psi^k+h\,\pa_i\pa_j\psi^k=0,
\]
so $L_k=h\psi^k$ is affine. Thus $\psi=(L_1/h,\dots,L_n/h)$ on the ball, i.e.\ $\psi$ is the restriction of the map $z\mapsto[h(z):L_1(z):\dots:L_n(z)]$ given by $n+1$ affine functions. This map is a projective transformation, i.e.\ the $(n+1)\times(n+1)$ matrix of the coefficients of $h,L_1,\dots,L_n$ is invertible. Otherwise a nontrivial combination $c_0h+\sum c_kL_k$ would vanish identically. Since $h\ne0$, this would give $c_0+\sum c_k\psi^k\equiv0$ with $(c_1,\dots,c_n)\ne0$, so the image of $\psi$ would lie in an affine hyperplane, contradicting the invertibility of $d\psi$. By the identity principle the same transformation represents $\psi$ on the connected set $V$. (For the general theory of second-order operators characterizing projective maps see \cite{MM94} and \cite[\S8, (104)--(105)]{Gun78}.)
\end{proof}

Families of locally linearizable fibers tangent to every complex hyperplane determine a global developing map into $\C\Pro^n$:

\begin{proposition}\label{prop:develop}
Let $M$ have a center $p$, and let $\{\rho_f\}_{f\in\mathcal S}$ be left inverses of a set $\mathcal S$ of leaves of centers of $M$ satisfying \textup{(L1)} and \textup{(L2)}, whose fibers are \emph{tangent to every complex hyperplane}: through every $x\in M$ and tangent to every complex hyperplane of $T_xM$ there is a fiber. (By Proposition~\textup{\ref{prop:complete}}, this holds for a linear retraction system under \textup{(Hp1)} and \textup{(Hp2)}.) There is $G\in\G(M)$, unique up to $\mathrm{PGL}(n+1,\C)$, such that:
\begin{enumerate}[label=\textup{(\alph*)}]
\item in a neighbourhood of every point of $\ol M$, $G$ composed with an affine chart is a linearizing chart;
\item the fibers of the system are exactly the connected components of the sets $G^{-1}(P)\cap M$, $P$ a projective hyperplane;
\item the lines of the system are exactly the lines of $G$.
\end{enumerate}
\end{proposition}
\begin{proof}
Let $(U_i,\psi_i)$ be linearizing charts covering $\ol M$, with $U_i$ connected. On a connected component $V$ of $U_i\cap U_j\cap M$, $\psi_j\circ\psi_i^{-1}$ is a holomorphic immersion. By hypothesis, through every point of $\psi_i(V)$ and tangent to every hyperplane there passes the image of a fiber piece, which $\psi_j\circ\psi_i^{-1}$ maps into a hyperplane. By Lemma~\ref{lem:rigidity}, $\psi_j\circ\psi_i^{-1}$ is projective on $\psi_i(V)$, and by continuity on the image of the corresponding component of $U_i\cap U_j$. Therefore the charts define a flat holomorphic projective structure on $\ol M$, smooth up to the boundary: viewing $\psi_i$ as a map into $\C^n\subset\C\Pro^n$, on every connected component $W$ of $U_i\cap U_j$ we have $\psi_i=\gamma_{ij}^W\circ\psi_j$ for a unique $\gamma_{ij}^W\in\mathrm{PGL}(n+1,\C)$. Uniqueness holds because an element of $\mathrm{PGL}(n+1,\C)$ is determined by its restriction to any nonempty open subset of $\C\Pro^n$, and $\psi_j(W)$ has nonempty interior.

The developing map is obtained by analytic continuation of a chart, as in \cite[\S3.4, Definition~3.4.2]{Thu97}; that construction uses only the two properties just stated, so it applies to the manifold with boundary $\ol M$. For the reader's convenience we recall it. Fix $x_0\in U_0$. Given a path $\alpha:[0,1]\to\ol M$ from $x_0$, choose $0=t_0<\dots<t_k=1$ and charts $U_{i_0}=U_0,U_{i_1},\dots,U_{i_{k-1}}$ with $\alpha([t_m,t_{m+1}])\subset U_{i_m}$, and put
\[
\psi^\alpha=\gamma_{i_0i_1}\gamma_{i_1i_2}\cdots\gamma_{i_{k-2}i_{k-1}}\circ\psi_{i_{k-1}},
\]
each $\gamma_{i_{m-1}i_m}$ being taken on the component of $U_{i_{m-1}}\cap U_{i_m}$ containing $\alpha(t_m)$. Thus $\gamma_{i_0i_1}\cdots\gamma_{i_{m-1}i_m}\circ\psi_{i_m}$ agrees near $\alpha(t_m)$ with the previous adjusted chart $\gamma_{i_0i_1}\cdots\gamma_{i_{m-2}i_{m-1}}\circ\psi_{i_{m-1}}$. The germ of $\psi^\alpha$ at $\alpha(1)$ does not depend on the subdivision or on the charts: refining a subdivision, or inserting a chart containing a subarc, changes the product by cocycle identities $\gamma_{ab}\gamma_{bc}=\gamma_{ac}$, which hold on triple intersections and hence, by the uniqueness above, on the relevant components. The germ is also unchanged under a homotopy of $\alpha$ with fixed endpoints: a homotopy $H:[0,1]^2\to\ol M$ can be cut into small squares each mapped into a single chart, and across each square the two ways of continuing differ by a product of $\gamma$'s that equals the identity by the cocycle identities. (These are the verifications of \cite[Exercise~3.4.1]{Thu97}.) Since $\ol M$ is simply connected (\S\ref{subsec:MA}), the germ of $\psi^\alpha$ at $x=\alpha(1)$ depends only on $x$, and $G(x)=\psi^\alpha(x)$ defines a map $G:\ol M\to\C\Pro^n$ which near every point equals $A\circ\psi_i$ for some chart and some $A\in\mathrm{PGL}(n+1,\C)$. Hence $G\in\G(M)$, and (a) holds by construction. Changing $x_0$ or $\psi_0$ composes $G$ with an element of $\mathrm{PGL}(n+1,\C)$; conversely, if $G'$ also satisfies (a), then near each point $G'=B\circ G$ with $B\in\mathrm{PGL}(n+1,\C)$ locally constant, hence constant since $\ol M$ is connected.

(b) Let $F$ be a fiber. Locally $G(F)$ lies in a hyperplane, and this hyperplane is locally constant along $F$; since $F$ is connected, $G(F)\subset P$ for one $P$, and $F$ lies in a component $C$ of $G^{-1}(P)\cap M$. $F$ is open in $C$ (both are smooth hypersurfaces) and closed in $M$, hence $F=C$. Conversely, let $C$ be a component of $G^{-1}(P)\cap M$ and $x\in C$. A fiber through $x$ tangent to $T_xC$ (which exists by hypothesis) is a component of some $G^{-1}(P')\cap M$, with $P'$ the hyperplane through $G(x)$ tangent to $dG(T_xC)$, so $P'=P$ and the fiber is $C$.

(c) Let $C$ be a line of the system, a component of $F_1\cap\dots\cap F_{n-1}$ with independent tangents at $x\in C$, and $F_j\subset G^{-1}(P_j)$. The $P_j$ are independent at $G(x)$, so $L=\bigcap P_j$ is a projective line, and $C\subset G^{-1}(L)$. Let $C'$ be the component of $G^{-1}(L)\cap M$ containing $C$. For each $j$, $C'$ is a connected subset of $G^{-1}(P_j)\cap M$ meeting $F_j$, so $C'\subset F_j$ by (b). Hence $C'\subset\bigcap F_j$, and $C'=C$. Conversely, a line $C'$ of $G$, a component of $G^{-1}(L)\cap M$, is a component of $\bigcap F_j$, where $P_1,\dots,P_{n-1}$ are independent hyperplanes containing $L$ and $F_j$ is the component of $G^{-1}(P_j)\cap M$ containing a point of $C'$ (a fiber, by (b)).
\end{proof}

\begin{remark}\label{rem:L2}
(L2) is a condition on the \emph{family} of fibers, not on a single retraction. If $\rho$ is any holomorphic submersion near $f(\ol\D)$ with $\rho\circ f=\mathrm{id}$, the fibers of $\rho$ alone are flattened on a whole neighbourhood of $f(\ol\D)$ by the coordinates $x\mapsto\bigl(\rho(x),L(\rho(x))(x-f(\rho(x)))\bigr)$. Here $L(\zeta):\C^n\to\C^{n-1}$ is a holomorphic family of linear maps with kernel $\C f'(\zeta)$. This is a local biholomorphism along $f(\ol\D)$, since $d\rho(f')=1$, and it is injective on $f(\ol\D)$, hence near it. Likewise, the fibers of up to $n$ retractions in general position are flattened simultaneously near a point by $(\rho_{f_1},\dots,\rho_{f_n})$. What (L2) requires is the simultaneous flattening of the fibers of all the $\rho_f$ through a point, which by Proposition~\ref{prop:complete} realize every tangent hyperplane. Under (L1), (L2), (Hp1) and (Hp2), Proposition~\ref{prop:complete} shows that the fibers form a system of complex hypersurfaces with exactly one through every contact element, and Proposition~\ref{prop:develop} shows that the projective structure is determined by it. Without (L2), (L1) and (Hp2) still give a fiber through every contact element, but neither uniqueness nor holomorphic dependence on the contact element, so the fibers need not form a system of the kind considered below. Suppose that the fibers form a holomorphic system of curves ($n=2$) with exactly one through each contact element, depending holomorphically on it. Locally this is the family of solutions of a holomorphic equation $u''=\Phi(z,u,u')$, and (L2) says that this equation is locally point-equivalent to $u''=0$. By Tresse's classical result this holds if and only if the two Tresse invariants vanish \cite{Tre96}; see \cite[Thm.~2.2]{BDE09}, where it is stated for real-analytic equations. The computation is formal and applies verbatim to holomorphic equations. For $n>2$, expressing (L2) through a curvature requires constructing and normalizing the Cartan geometry of the hypersurface system, which we do not do; there (L2) is assumed in its geometric form.
\end{remark}

\section{The harmonic margin}\label{sec:margin}
In this section we introduce the main analytic tool of the paper: a harmonic function along the leaves of a Monge--Amp\`ere exhaustion which measures the strong linear convexity of the images of its level sets.

Fix a center $p$, $\tau=\tau_p$, and $G\in\G(M)$. For $x\in\ol M\setminus\{p\}$ and $X\in\ker\pa\tau(x)$ let $\mathcal H_G(x)(X)$ be the real Hessian of $\tau\circ G^{-1}$ at $G(x)$ on $dG_x(X)$, computed in an affine chart of $\C\Pro^n$ near $G(x)$ with the local inverse of $G$. On complex tangent vectors of the level set it does not depend on the affine chart, by the remark after \eqref{eq:slc-hess}. By \eqref{eq:slc-hess}, $G(S_p(r))$ is strongly linearly convex at $G(x)$ ($\tau(x)=r^2$, with respect to the image of the ball) iff $\mathcal H_G(x)>0$ on $\ker\pa\tau(x)\setminus\{0\}$; for $x\in\pa M$ this is $\beta_G(x)<1$.

We call the function $m$ below the \emph{harmonic margin}. It measures the margin by which strong linear convexity of the images of the level sets holds along a leaf, and it is harmonic in the leaf variable. The idea goes back to \cite[\S5]{Pat84}: for a strongly convex domain, in its own affine coordinates, the convexity of the sublevel sets of the exhaustion is obtained there from a harmonic function built along Lempert's extremal discs from a variation of the discs and their holomorphic duals.

\begin{proposition}\label{prop:margin}
Let $v\in\pa I_p$, $f=f_{p,v}$, $v(t)$ a smooth curve in $\pa I_p$ with $v(0)=v$, $h=\dot v(0)\in\ker\pa\kob_p^2(v)\setminus\{0\}$, and $V(\xi)=\frac{d}{dt}f_{p,v(t)}(\xi)|_{t=0}$ \textup{(}here and below, a dot denotes the derivative with respect to $t$ at $t=0$\textup{)}. Then:
\begin{enumerate}[label=\textup{(\alph*)}]
\item $V$ is holomorphic on $\D$, smooth on $\ol\D$, $V(0)=0$, $V'(0)=h$, and $0\ne V(\xi)\in\ker\pa\tau(f(\xi))$ for $\xi\ne0$;
\item $m(\xi)=\mathcal H_G(f(\xi))(V(\xi))/|\xi|^2$ extends to a function continuous on $\ol\D$ and harmonic on $\D$, with $m(0)=D^2\kob_p^2(v)(h,h)$;
\item for $\xi_0\ne0$ and $0\ne X\in\ker\pa\tau(f(\xi_0))$ there is such a curve with $V(\xi_0)=X$.
\end{enumerate}
\end{proposition}
\begin{proof}
(a) $V$ is holomorphic and smooth by \ref{F:leaves}; $V(0)=0$, $V'(0)=h$. Since $\tau(f_{p,v(t)}(\xi))=|\xi|^2$, $d\tau(V)=0$, i.e.\ $\mathrm{Re}(\bar\xi g)=0$ with $g=\langle V,\alpha_f\rangle$ holomorphic and $g(0)=0$. Hence $g=\xi k$ with $\mathrm{Re}\,k=0$, hence $k\equiv ic$, and $c=g'(0)=\langle h,\alpha_f(0)\rangle=\langle h,\pa\kob_p^2(v)\rangle=0$ (Lemma~\ref{lem:dual}). Hence $V(\xi)\in\ker\alpha_f(\xi)=\ker\pa\tau(f(\xi))$, and $V(\xi)\ne0$ because $w\mapsto f_{p,w}(\xi)$ is a diffeomorphism of $\pa I_p$ onto $S_p(|\xi|)$ and $h\ne0$.

(b) Near $\xi_1\in\ol\D\setminus\{0\}$ work in an affine chart near $G(f(\xi_1))$: put $\tilde\tau=\tau\circ G^{-1}$, $\tilde f_t=G\circ f_{p,v(t)}$, $\tilde\alpha=\alpha_f\circ dG^{-1}$, so that $\pa\tilde\tau(\tilde f_0(\xi))=\bar\xi\tilde\alpha(\xi)$, and write $\dot{\tilde f}=\pa_t\tilde f_t|_{t=0}=dG(V)$ and $\ddot{\tilde f}=\pa_t^2\tilde f_t|_{t=0}$. Differentiating $\tilde\tau(\tilde f_t(\xi))=|\xi|^2$ twice in $t$ at $0$,
\[
D^2\tilde\tau(\tilde f_0)(\dot{\tilde f},\dot{\tilde f})+2\,\mathrm{Re}\bigl(\bar\xi\langle\ddot{\tilde f},\tilde\alpha\rangle\bigr)=0 .
\]
The first term is $\mathcal H_G(f(\xi))(V(\xi))$. Thus $m=-2\,\mathrm{Re}\bigl(\langle\ddot{\tilde f},\tilde\alpha\rangle/\xi\bigr)$ near $\xi_1$, the real part of a holomorphic function, smooth up to $\pa\D$. Near $\xi=0$ use an affine chart near $G(p)$: the same formula holds, with $\ddot{\tilde f}(0)=0$ since $\tilde f_t(0)=G(p)$; so $m$ is harmonic on $\D$. For the value at $0$, the chain rule gives $\mathcal H_G(x)(X)=D^2\tau(x)(X,X)+O(|d\tau(x)||X|^2)$, and $|d\tau(f(\xi))|,|V(\xi)|=O(|\xi|)$. With $\xi=\epsilon e^{i\varphi}$ and $\tau_\epsilon(z)=\tau(p+\epsilon z)/\epsilon^2$,
\[
\frac{D^2\tau(f(\xi))(V(\xi),V(\xi))}{|\xi|^2}=D^2\tau_\epsilon\Bigl(\tfrac{f(\xi)-p}{\epsilon}\Bigr)\Bigl(\tfrac{V(\xi)}{\epsilon},\tfrac{V(\xi)}{\epsilon}\Bigr)\longrightarrow D^2\kob_p^2(e^{i\varphi}v)(e^{i\varphi}h,e^{i\varphi}h)=D^2\kob_p^2(v)(h,h)
\]
by \ref{F:ind} and circularity.

(c) Choose $v(t)$ with $\frac{d}{dt}f_{p,v(t)}(\xi_0)|_0=X$ (\ref{F:leaves}). The computation in (a) gives $g=ic\xi$; since $X$ is complex tangent, $g(\xi_0)=0$, so $c=0$ and $\langle h,\pa\kob_p^2(v)\rangle=0$, with $h\ne0$.
\end{proof}

\begin{corollary}\label{cor:propagation}
If $p$ is a center and $G\in\G(M)$ satisfies $\beta_G<1$ on $\pa M$, then every $G(S_p(r))$, $0<r<1$, is strongly linearly convex at each of its points, with respect to the image of $B_p(r)$, and $I_p$ is strongly convex.
\end{corollary}
\begin{proof}
For $|\theta|=1$, $V(\theta)$ is a non-zero complex tangent vector of $\pa M$, so $m(\theta)>0$. By the minimum principle $m>0$ on $\ol\D$. By Proposition~\ref{prop:margin}(c), positivity at $\xi_0$ gives the first claim. Positivity at $0$, for all $h$, gives $D^2\kob_p^2(v)>0$ on $\ker\pa\kob_p^2(v)\setminus\{0\}$, and Lemma~\ref{lem:gauss} gives the second.
\end{proof}

For $G=\mathrm{id}$ and $M$ strongly convex, this is the argument of \cite[Thm.~5.4]{Pat84} for the strong convexity of the sublevel sets of $\tau_p$ (which in that case are Kobayashi balls). We point out that here $G$ may be any holomorphic immersion into $\C\Pro^n$: the margin is harmonic in every chart, and only its boundary values depend on $G$.

\begin{remark}\label{rem:balls}
(1) Let $D$ be a smoothly bounded strongly linearly convex domain. Then every point is a center, $\tau_p=\tanh^2k_D(p,\cdot)$ \ref{S:center}, and $G=\mathrm{id}$ satisfies $\beta_G<1$ on $\pa D$. By Corollary~\ref{cor:propagation}, \emph{the Kobayashi balls $\{k_D(p,\cdot)<R\}$ are smoothly bounded strongly linearly convex domains}, hence Lempert domains \cite{KW13}. This answers, for this class, the questions in \cite[Remarks~7 and 14]{NZ26}, where these balls are shown to be $\C$-strictly $\C$-convex; for strongly convex domains it is \cite[Thm.~5.4]{Pat84}.

(2) Corollary~\ref{cor:propagation} has a chart-free reading. Let $x=f(\zeta)\in S_p(r)$, with $f$ a leaf of $\tau_p$, let $\rho$ be a left inverse of $f$, and let $\Phi=\rho^{-1}(\zeta)$, which is tangent to $\ker\pa\tau_p(x)$ at $x$ (Lemma~\ref{lem:leftinv-diff}). Under (Hp2), $\tau_p|_\Phi$ attains its minimum $r^2$ only at $x$ (Remark~\ref{rem:lempert}): the fibers are supporting hypersurfaces of the balls. If $G$ maps $\Phi$ near $x$ into a hyperplane, as the developing map of a linear retraction system does, then $\mathcal H_G(x)$ on $\ker\pa\tau_p(x)$ is the real Hessian at $x$ of $\tau_p|_\Phi$, which is intrinsic because $x$ is a critical point. Thus the conclusion of Corollary~\ref{cor:propagation} is that this minimum is non-degenerate: an intrinsic strong linear convexity of the balls with respect to the projective structure.
\end{remark}

\section{A realization criterion}\label{sec:criterion}
In this section we show that, once a center is given, an immersion of $\ol M$ into $\C\Pro^n$ with strongly linearly convex boundary image is a realization, provided that an incidence condition on its lines is satisfied:

\begin{proposition}\label{prop:criterion}
Let $M\subset\C^n$ be a bounded strongly pseudoconvex domain with $C^\infty$ boundary, $p\in M$ a center, and $G\in\G(M)$ such that \textup{(a)} $\beta_G<1$ on $\pa M$, and \textup{(b)} the closures in $\ol M$ of two distinct lines of $G$ meet in at most one point. Then $G$ is injective on $\ol M$, and after a projective transformation it maps $M$ biholomorphically onto a smoothly bounded strongly linearly convex domain of $\C^n$.
\end{proposition}

The proof relies on a local description of two boundary sheets with the same image point:

\begin{lemma}\label{lem:sheets}
Let $G\in\G(M)$, let $Y\subset\ol M$ be closed, with boundary $\pa Y$ in $\C^n$ and interior $Y^\circ=Y\setminus\pa Y$, and assume $G$ is injective on $Y^\circ$. Let $x_1\ne x_2$ be points of $\pa Y$ with $G(x_1)=G(x_2)=o$, near which $Y$ is a smooth manifold with boundary. Choose disjoint neighbourhoods $U_1,U_2$ of $x_1,x_2$ in $\ol M$ such that $G|_{U_j}$ is a diffeomorphism onto its image and $\pa Y\cap U_j$ is a smooth real hypersurface, and set
\[
\Sigma_j=G(\pa Y\cap U_j),\qquad W_j=G(Y^\circ\cap U_j)\qquad(j=1,2).
\]
Thus $\Sigma_j$ is a smooth real hypersurface through $o$ (the image of the boundary sheet of $Y$ at $x_j$), and $W_j$ is the part of a neighbourhood of $o$ lying on one side of $\Sigma_j$. Then, in an affine chart at $o$, $\Sigma_1$ and $\Sigma_2$ have the same real tangent hyperplane $T$ at $o$, and $W_1$, $W_2$ lie on opposite sides of $T$. Every projective line $L\ni o$ with $T_oL\not\subset T$ meets $W_1$ and $W_2$ in every neighbourhood of $o$.
\end{lemma}
\begin{proof}
The neighbourhoods $U_j$ exist because $G$ has invertible differential on $\ol M$ (inverse function theorem, applied to a smooth extension of $G$ when $x_j\in\pa M$) and $Y$ is a manifold with boundary near $x_j$. $W_1\cap W_2=\emptyset$ by injectivity of $G$ on $Y^\circ$. If $T_o\Sigma_1\ne T_o\Sigma_2$, or if $T_o\Sigma_1=T_o\Sigma_2$ with $W_1,W_2$ on the same side, then $W_1\cap W_2$ contains points near $o$, a contradiction. A complex line $L$ with $T_oL\not\subset T$ is transverse to both $\Sigma_j$ at $o$, so it has points arbitrarily close to $o$ on the side of each $\Sigma_j$ containing $W_j$, that is, in $W_j$.
\end{proof}

In the applications below, $Y=\overline B_p(r_0)$ with $\pa Y=S_p(r_0)$, or $Y=\ol M$ with $\pa Y=\pa M$; in both cases $\Sigma_1,\Sigma_2$ are the two pieces of $G(\pa Y)$ through $o$, coming from neighbourhoods of the two preimages $x_1,x_2$.

\begin{proof}[Proof of Proposition~\textup{\ref{prop:criterion}}]
We write $B_p(r)=\{\tau_p<r^2\}$ for the open sublevel set of $\tau_p$ and $\overline B_p(r)=\{\tau_p\le r^2\}$ for its closure, a compact manifold with boundary $S_p(r)$. By Corollary~\ref{cor:propagation}, every $G(S_p(r))$ is strongly linearly convex at each of its points. Let
\[
R=\{r\in(0,1):\ G\text{ is injective on the closed ball }\overline B_p(r)\text{ and }G(\overline B_p(r))\text{ lies in an affine chart}\}.
\]
If $r\in R$ and $r'<r$, then $r'\in R$; and $R\supset(0,r_1)$ for some $r_1>0$, since $G$ is a local diffeomorphism at $p$ and the closed balls shrink to $p$.

\emph{$R$ is open.} Let $r\in R$ and $K=\overline B_p(r)$. An immersion injective on a compact set $K$ is injective on a neighbourhood of $K$ (otherwise there are $x_k\ne x_k'$ with equal images converging to $x,x'\in K$, contradicting injectivity on $K$ if $x\ne x'$ and local injectivity if $x=x'$). If $G(K)$ misses a hyperplane $H$, so does the image of a neighbourhood. Neighbourhoods of $\ol{B_p(r)}$ contain $\ol{B_p(r')}$ for some $r'>r$.

\emph{$R=(0,1)$.} Let $r_0=\sup R$ and suppose $r_0<1$; by openness $r_0\notin R$. We derive a contradiction in three steps.

\emph{Step 1: the open ball.} The open ball is the increasing union $B_p(r_0)=\bigcup_{r<r_0}\overline B_p(r)$, so $G$ is injective on the \emph{open} ball $B_p(r_0)$. For $r<r_0$, $G$ maps $\overline B_p(r)$ homeomorphically onto its image, so $\Omega_r=G(B_p(r))$ is a bounded domain with smooth boundary $G(S_p(r))$ in an affine chart, strongly linearly convex, hence $\C$-convex by Lemma~\ref{lem:Cconvex}(a). By Lemma~\ref{lem:Cconvex}(b), $\Omega=G(B_p(r_0))=\bigcup_{r<r_0}\Omega_r$ is $\C$-convex, and $G:B_p(r_0)\to\Omega$ is a homeomorphism.

\emph{Step 2: the closed ball.} Suppose that $G$ is not injective on the closed ball $\overline B_p(r_0)$: $G(x_1)=G(x_2)=o$ with $x_1\ne x_2$ in $\overline B_p(r_0)$. If $x_1\in B_p(r_0)$, points near $x_2$ in $B_p(r_0)$ have images near $o$, which are images of points near $x_1$, contradicting injectivity on $B_p(r_0)$. Hence $x_1,x_2\in S_p(r_0)$. By Lemma~\ref{lem:sheets} (with $Y=\overline B_p(r_0)$), every projective line $L\ni o$ with $T_oL\not\subset T$ meets $\Omega$ near $o$ in points $a_j$ of the image of a neighbourhood of $x_j$. $L\cap\Omega$ is connected and $G:B_p(r_0)\to\Omega$ is a homeomorphism, so $G^{-1}(L)\cap B_p(r_0)$ is connected and lies in one line $C_L$ of $G$. Letting $a_j\to o$, the preimages tend to $x_j$, and $C_L$ is closed in $M$; so $x_1,x_2\in C_L$. Two such lines $L\ne L'$ give $C_L\ne C_{L'}$ (near $x_1$ their images are pieces of different lines through $o$), both containing $x_1$ and $x_2$: this contradicts (b). Therefore $G$ is injective on the closed ball $\overline B_p(r_0)$, and $\overline\Omega=G(\overline B_p(r_0))$ is the closure of $\Omega$, with smooth boundary $G(S_p(r_0))$, strongly linearly convex.

\emph{Step 3: an affine chart.} Let $o\in\pa\Omega$ and $H$ the complex tangent hyperplane at $o$. By Lemma~\ref{lem:Cconvex}(c), $H\cap\ol\Omega=\{o\}$. In an affine chart at $o$, translate $H$ slightly in the outer normal direction: near $o$ the translate misses $\ol\Omega$ by strong linear convexity, and away from $o$ by compactness. Thus $\overline\Omega$ lies in an affine chart. With Step 2 this gives $r_0\in R$, a contradiction. Hence $R=(0,1)$.

\emph{Injectivity on $\ol M$.} $G$ is injective on $M$, and $G(M)=\bigcup_{r<1}G(B_p(r))$ is $\C$-convex. A point of $M$ and a point of $\pa M$ have distinct images, as above. If $y_1\ne y_2\in\pa M$ and $G(y_1)=G(y_2)=o$, Lemma~\ref{lem:sheets} with $Y=\ol M$ and the same argument give, for two projective lines $L\ne L'$ through $o$ transverse to $T$, two distinct lines $C_L\ne C_{L'}$ of $G$ whose closures both contain $y_1$ and $y_2$, contradicting (b). Therefore $G$ is an injective immersion of $\ol M$, i.e.\ an embedding, $G(M)$ is a domain with smooth boundary $G(\pa M)$, strongly linearly convex by (a). By the argument at the end of the previous step, $G(\ol M)$ lies in an affine chart.
\end{proof}

\begin{remark}
Proposition~\ref{prop:criterion} is not a characterization in the sense of Theorem~\ref{thm:main}: its hypothesis is a map which turns out to be the realization. Without (b), a map with $\beta_G<1$ is a realization if it is injective on $\pa M$ (a degree argument). The content of the proposition is that, once a center is given, injectivity follows from an incidence property of complex curves. In Theorem~\ref{thm:main} the map $G$ and its lines are produced by the retraction system.
\end{remark}

\section{The peaking lemma}\label{sec:peaking}
In this section we show that, in coordinates in which the fibers of a left inverse are flat, quadratic peaking is equivalent to the strong linear convexity of the boundary along the boundary circle of the disc. We have the following:

\begin{lemma}\label{lem:peaking}
Let $f$ be a leaf of a center $p$, $y=f(\theta)$, $|\theta|=1$, and $\rho$ a left inverse of $f$, continuous on $\ol M$ and $C^2$ near $y$. Let $G\in\G(M)$ map the fibers of $\rho$ near $y$ into hyperplanes, and work in an affine chart at $G(y)$. Let $\tilde r=\tau_p\circ G^{-1}-1$, with Levi form $A$ and complex Hessian $B$ at $G(y)$, and $N=\theta(G\circ f)'(\theta)$. For $w$ complex tangent to $G(\pa M)$ at $G(y)$, the intersection of $G(\pa M)$ with the real affine subspace $G(y)+\C w+\R N$ is, near $G(y)$, a smooth real surface
\[
\{z(t)=G(y)+tw+s(t)N:\ t\in\C\ \text{small}\},
\]
with $s$ real-valued; it is tangent to the complex line $G(y)+\C w$ at $G(y)$, but it is not a complex curve, since $t\mapsto z(t)$ is not holomorphic unless $s\equiv0$. Along it,
\[
1-|\rho(G^{-1}z(t))|^2=A(w,\bar w)|t|^2+\mathrm{Re}\bigl(B(w,w)t^2\bigr)+O(|t|^3),
\]
uniformly in $\theta$ and $|w|\le1$.
\end{lemma}
\begin{proof}
Put $\tilde f=G\circ f$ and $\tilde\alpha=\alpha_f\circ dG^{-1}$. By Lemma~\ref{lem:dual}, $\pa\tilde r(G(y))=\bar\theta\tilde\alpha(\theta)$ and $\langle\tilde f',\tilde\alpha\rangle=1$; so $\langle w,\tilde\alpha(\theta)\rangle=0$ and $\pa\tilde r(N)=1$. By Lemma~\ref{lem:leftinv-diff}, the fiber of $\rho\circ G^{-1}$ through $\tilde f(\zeta)$ lies in $\{\Phi(z,\zeta)=0\}$, $\Phi(z,\zeta)=\langle z-\tilde f(\zeta),\tilde\alpha(\zeta)\rangle$. Extend $\tilde f,\tilde\alpha$ smoothly across $\pa\D$. Since $\pa_\zeta\Phi(\tilde f(\zeta),\zeta)=-1$, the implicit function theorem gives a $C^2$ solution $\zeta(z)$ near $(G(y),\theta)$, and by continuity of $\rho$ and uniqueness, $\rho\circ G^{-1}=\zeta(\cdot)$ on $G(\ol M)$ near $G(y)$. Since $d\tilde r(N)=2\,\mathrm{Re}\,\pa\tilde r(N)=2\ne0$, the real direction $N$ is transverse to $G(\pa M)$; so, by the real implicit function theorem, for each small $t\in\C$ there is a unique small $s=s(t)\in\R$ with $\tilde r(G(y)+tw+sN)=0$, and $s$ depends smoothly on $t$. By \eqref{eq:taylor}, this equation reads $2s+A|t|^2+\mathrm{Re}(Bt^2)+O(|s||t|+s^2+|t|^3)=0$, so $s(t)=-\frac12\bigl(A|t|^2+\mathrm{Re}(Bt^2)\bigr)+O(|t|^3)$; in particular $z(t)=G(y)+tw+O(|t|^2)$. (When $A(w,\bar w)|t|^2+\mathrm{Re}(B(w,w)t^2)>0$ for $t\ne0$, as in the proof of Theorem~\ref{thm:main}, $s(t)<0$ for small $t\ne0$: the surface bends away from the complex line $G(y)+\C w$ into $G(M)$, consistently with the strong pseudoconvexity of $G(\pa M)$, which contains no complex curve.) Writing $\zeta(z(t))=\theta+\delta$,
\[
0=\langle tw+sN-\delta\tilde f'(\theta),\tilde\alpha(\theta)\rangle+O\bigl(|\delta|(|t|+|\delta|)+|t|^3\bigr)=\theta s-\delta+O\bigl(|\delta|(|t|+|\delta|)+|t|^3\bigr),
\]
so $\delta=\theta s(t)+O(|t|^3)$ and $|\rho|^2=1+2s(t)+O(|t|^3)$.
\end{proof}

\begin{remark}\label{rem:hessian}
Quadratic peaking has an intrinsic second-order meaning: let $u=1-|\rho|^2$. At $y=f(\theta)$, $u(y)=0$ and $du(y)=-2\mathrm{Re}(\bar\theta\alpha_f(\theta))\ne0$, so the real Hessian of $u$ at $y$, as a function on $\ol M$, is not invariant: a change of coordinates $\phi$ adds $du(D^2\phi(\cdot,\cdot))$. The restriction $u|_{\pa M}$ is $\ge0$ near $f(\pa\D)$ and vanishes on it, so every point of the circle is critical for $u|_{\pa M}$, and its Hessian there is intrinsic. The tangent $\nu=i\theta f'(\theta)$ to the circle is not complex tangent ($\pa\tau_p(\nu)=i$), so $T_y\pa M=H_y\oplus\R\nu$. The Hessian vanishes on $\nu$, and on $H_y$ it is $A|t|^2+\mathrm{Re}(Bt^2)$ by Lemma~\ref{lem:peaking}, in any chart in which the fibers are flat. Therefore the following are equivalent and invariant: positivity of this Hessian on $H_y$ along the circle; Morse--Bott non-degeneracy of the critical circle; quadratic peaking near the circle; and $\beta_G<1$ on $f(\pa\D)$ for any $G$ flattening the fibers. The boundary ratio depends on the coordinates, but in coordinates in which the fibers of a left inverse are flat it becomes invariant, and quadratic peaking is its intrinsic form.
\end{remark}

\section{\texorpdfstring{Proofs of Theorems~\ref{thm:main} and~\ref{thm:onecenter}}{Proofs of Theorems A and B}}\label{sec:proof}
Both proofs have the same structure. Necessity is the easier direction: a realization carries Lempert's exhaustions and left inverses back to $M$. Sufficiency assembles \S\S\ref{sec:system}--\ref{sec:peaking}: the fibers define a developing map $G$ (Proposition~\ref{prop:develop}), quadratic peaking gives $\beta_G<1$ on $\pa M$ (Lemma~\ref{lem:peaking}), and the realization criterion (Proposition~\ref{prop:criterion}) shows that $G$ is a realization.

\subsection{Proof of Theorem~\ref{thm:main}}
\emph{Necessity.} Let $F:M\to D$ be a realization; it extends to a diffeomorphism $\ol M\to\ol D$ \cite{Fef74}. By \ref{S:center} and Lemma~\ref{lem:invariance}, $M$ satisfies (Hp1). Corollary~\ref{cor:propagation} with $G=F$ gives (Hp2). The discs of $\F$ are mapped by $F$ onto the complex geodesics of $D$; let $\rho_f=\rho_{F\circ f}\circ F$ with $\rho_{F\circ f}$ Lempert's left inverse \ref{S:retract}.
\begin{itemize}
\item (L1): $\rho_{F\circ f\circ\phi}=\phi^{-1}\circ\rho_{F\circ f}$, since the defining equation is reparametrized by $\phi$. The fibers are the affine sections $F^{-1}(P\cap D)$, smooth, and connected because $D$ is $\C$-convex. $d\rho_f\ne0$ by implicit differentiation of $\langle z-f(\lambda),\tilde f(\lambda)\rangle=0$. Continuity on $\ol M$ is \ref{S:retract}, and $C^2$ regularity near $f(\pa\D)$ follows from the implicit function theorem as in Lemma~\ref{lem:peaking}.
\item (L2): $F$ is a global linearizing chart.
\item (L3): quadratic peaking near the circle follows from Lemma~\ref{lem:peaking} with $G=F$ and $\beta_F<1$. (In fact the estimate holds on all of $\pa M$, see Remark~\ref{rem:slc}.)
\item (L4): the lines of the system are the sets $F^{-1}(L\cap D)$ (Proposition~\ref{prop:develop}(c) with $G=F$, and $\C$-convexity), and their closures lie in $F^{-1}(L\cap\ol D)$. Two distinct affine lines meet at most once.
\end{itemize}

\emph{Sufficiency.} Let $G$ be the developing map of Proposition~\ref{prop:develop}. Fix a center $p$. Every $y\in\pa M$ lies on a boundary circle $f(\pa\D)$ of a leaf $f$ of $\tau_p$. In an affine chart at $G(y)$, $G$ maps the fibers of $\rho_f$ near $y$ into hyperplanes. By (L3), $1-|\rho_f|^2\ge c\,|t|^2$ along the surfaces $\{z(t)\}$ of Lemma~\ref{lem:peaking}, whose points have distance from the circle comparable to $|t|$. Hence $A(w,\bar w)|t|^2+\mathrm{Re}(B(w,w)t^2)>0$ for $t\ne0$, i.e.\ $\beta_G(y)<1$. By Proposition~\ref{prop:develop}(c), (L4) is condition (b) of Proposition~\ref{prop:criterion}, which applies and gives a realization. \qed

\subsection{Proof of Theorem~\ref{thm:onecenter}}
Theorem~\ref{thm:onecenter} assumes nothing at the points other than $p$, and no convexity of the indicatrices. In the proof of Theorem~\ref{thm:main}, (Hp2) serves only to show, through Proposition~\ref{prop:complete}, that at every point the fibers are tangent to every complex hyperplane, so that their tangent hyperplanes cover all directions. In Theorem~\ref{thm:onecenter} this property is assumed directly, for the fibers of the left inverses of the leaves of $p$.
\begin{proof}
\emph{Necessity.} We may assume $M=D$ is strongly linearly convex, and take for $\rho_v$ Lempert's left inverses of the leaves $f_{p,v}$; (L1)--(L4) hold as in \S\ref{sec:proof}. Their fibers are affine hyperplane sections, and we show that every hyperplane section $H\cap D\ne\emptyset$ is one of them; then the fibers through each $x\in D$ realize every complex hyperplane of $T_xD$. Recall that the fiber of the left inverse of $f=f_{p,v}$ over $\zeta$ is $(f(\zeta)+\ker\alpha_f(\zeta))\cap D$: its tangent at $f(\zeta)$ is $\ker\alpha_f(\zeta)$ by Lemma~\ref{lem:leftinv-diff}, and it is the whole affine section, which is connected by $\C$-convexity. If $p\in H$, Lemma~\ref{lem:gauss} gives $v\in\pa I_p$ with $\ker\pa\kob_p^2(v)=H-p$, and $H\cap D$ is the fiber over $0$ of the left inverse of $f_{p,v}$, because $\alpha_f(0)=\pa\kob_p^2(v)$ (Lemma~\ref{lem:dual}). If $p\notin H$, then $\tau_p$ attains its minimum $r^2$ on $H\cap D$ at some $x$, since $\tau_p\to1$ at $\pa D$ and $\tau_p<1$ on $H\cap D$; and $0<r<1$. At $x$, $\tau_p|_H$ is critical, so the complex subspace $H-x$ lies in $\ker d\tau_p(x)$, hence in $\ker\pa\tau_p(x)$, and by dimension $H=x+\ker\pa\tau_p(x)$. By \ref{F:leaves}, $x=f(\zeta)$ for a leaf $f=f_{p,v}$ and $|\zeta|=r$, and $\ker\pa\tau_p(x)=\ker\alpha_f(\zeta)$ (Lemma~\ref{lem:dual}). Therefore $H\cap D$ is the fiber of the left inverse of $f$ over $\zeta$.

\emph{Sufficiency.} Proposition~\ref{prop:develop}, applied to the leaves of $p$, gives a developing map $G$ in which the fibers of the $\rho_v$ are flat and the lines of the system are the lines of $G$. The boundary circles of the leaves of $p$ cover $\pa M$, so (L3) and the peaking lemma give $\beta_G<1$ on $\pa M$, exactly as in the proof of Theorem~\ref{thm:main}. Lemma~\ref{lem:peaking} uses only Lemmas~\ref{lem:dual} and \ref{lem:leftinv-diff}, which concern the center $p$. (L4) is condition (b) of Proposition~\ref{prop:criterion}, which needs only the center $p$ and gives a realization. The last statement follows from the necessity part of Theorem~\ref{thm:main}.
\end{proof}

\section{Remarks and examples}\label{sec:remarks}
In this section we collect some examples and remarks on the hypotheses of Theorem~\ref{thm:main}, and we discuss the relations of quadratic peaking with the convexity of the indicatrices and with the Carath\'eodory metric.

\begin{example}\label{ex:shear}
A domain may carry several linear retraction systems, which are not distinguished by its Kobayashi geometry: on the unit ball $\B^2$, the line sections give a linear retraction system: Lempert's left inverses of the ball. Let $\Phi_\varepsilon(z,w)=(z,w+\varepsilon z^N)$, $N\ge3$, $\varepsilon$ small. Then $\Phi_\varepsilon(\B^2)$ is strongly linearly convex, $\Phi_\varepsilon$ is a realization, and the pull-backs of Lempert's left inverses of $\Phi_\varepsilon(\B^2)$ form a second system, with fibers $\Phi_\varepsilon^{-1}(P)$, which are not affine. Thus the retraction system is not determined by the Kobayashi geometry. This does not exclude that a canonical rule, singling out a system by some additional property, gives a necessary condition; we do not know such a rule.
\end{example}

\begin{remark}
We now discuss the role of each of the four conditions of a linear retraction system, and what is known about their dependence on (Hp1) and (Hp2):
\begin{enumerate}[leftmargin=*]
\item Under (Hp1), the existence of holomorphic left inverses of all discs of $\F$ is equivalent to the equality $\gamma_M=\kob_M$ of the Carath\'eodory--Reiffen and Kobayashi--Royden metrics (Proposition~\ref{prop:cara}). It is not known whether it follows from (Hp1) and (Hp2).
\item A family of holomorphic curves through all contact elements in a range of directions, with good local incidence, need not be flat. For $n=2$, consider $u''=u^2$. A point transformation reduces $u''=F(z,u)$ to $u''=0$ only if $F_{uu}\equiv0$, so its solutions are the geodesics of a non-flat holomorphic projective structure. Fix $u_0\in\C$ and $K>0$, put $Q=2(|u_0|+1)$, and consider solutions defined on a common base disc $\D_\delta=\{|z-z_0|<\delta\}$ with $|u-u_0|<1$ on all of $\D_\delta$. By the existence theorem for holomorphic ODEs with uniform bounds, for $\delta$ small (depending on $u_0$ and $K$) every contact element $(z_1,u_1,p)$ with $|z_1-z_0|<\delta/2$, $|u_1-u_0|<1/2$, $|p|\le K$ is tangent to such a solution. Two distinct such solutions $u_1,u_2$ have graphs over $\D_\delta$ meeting at most once, provided $4Q\delta^2<1$. Indeed $w=u_1-u_2$ satisfies $w''=qw$ with $q=u_1+u_2$, and $|q|\le Q$ on all of $\D_\delta$, so on every segment $[a,z]\subset\D_\delta$. If $w(a)=0$, then $w'(a)\ne0$ by uniqueness, and $w(z)=w'(a)(z-a)+\int_{[a,z]}(z-s)q(s)w(s)\,ds$. This gives $\sup_{\D_\delta}|w|\le4\delta|w'(a)|$, and then $|w(z)|\ge|w'(a)||z-a|(1-4Q\delta^2)>0$ for $z\ne a$. Therefore the solutions over $\D_\delta$ realize every contact element with slope in the bounded range $|p|\le K$ near $(z_0,u_0)$, and they meet pairwise at most once; the example says nothing about contact elements of unbounded slope. Each one-parameter subfamily forming a foliation can be straightened separately. This example does not show that (L2) is independent of the remaining conditions of Theorem~\ref{thm:main}: that would require realizing such curves as the fibers of retractions satisfying (L1), (L3) and (L4) on a domain satisfying (Hp1) and (Hp2), which we do not address. The proof uses (L2) only to produce a developing map, i.e.\ a global immersion in which all fibers are flat.
\item (L3) is local near the boundary circles; global peaking on all of $\pa M$ is a consequence of the other conditions (Remark~\ref{rem:slc}). By Lemma~\ref{lem:peaking}, (L3) says that $G(\pa M)$ is strongly linearly convex along each boundary circle in the charts of the structure. By Proposition~\ref{prop:mean}, (Hp2) is the positivity, along each leaf, of the \emph{average} of the transversal Hessians of the peak function; (L2)--(L3) ask for their \emph{pointwise} positivity, for retractions whose fibers are flat in one structure.
\item (L4) is the only global incidence axiom. It is used only to exclude a self-contact of the image of a level set $S_p(r)$, or of $\pa M$, at the first radius where injectivity fails. Whether it follows from (Hp1), (Hp2), (L1)--(L3) is a complex Hadamard problem. In the strongly convex case the corresponding role is played by Hadamard's theorem \cite{Had97}: a compact immersed hypersurface with positive definite second fundamental form is embedded. The interior part of (L4) can be replaced by a leafwise condition, since any two points of $M$ lie on a disc of $\F$: for every $f\in\F$ and $\zeta\ne\eta$ in $\D$, the point $f(\eta)$ lies on no fiber having the same developed hyperplane as the fiber of $\rho_f$ through $f(\zeta)$. This makes $G$ injective on $M$; the boundary part of (L4), excluding self-contact of $G(\pa M)$, has no leafwise substitute unless two boundary points always lie on the closure of a disc of $\F$.
\end{enumerate}
\end{remark}

\subsection*{Quadratic peaking and the convexity of the indicatrix}
The harmonic margin relates the peaking condition to the convexity of the indicatrix, through a mean value formula:

\begin{proposition}\label{prop:mean}
Let $p$ be a center, $v\in\pa I_p$, $f=f_{p,v}$, and let $\rho$ be a left inverse of $f$, continuous on $\ol M$ and $C^2$ near $f(\pa\D)$. Let $G$ be a holomorphic immersion of a neighbourhood of $f(\ol\D)$ in $\ol M$ into $\C\Pro^n$, smooth up to $\pa M$, mapping the fibers of $\rho$ near $f(\pa\D)$ into hyperplanes. Put $u=1-|\rho|^2$. Then for every $h\in\ker\pa\kob_p^2(v)$, with $V$ as in Proposition~\textup{\ref{prop:margin}},
\[
D^2\kob_p^2(v)(h,h)=\int_{\pa\D}\mathrm{Hess}_{f(\theta)}\bigl(u|_{\pa M}\bigr)\bigl(V(\theta),V(\theta)\bigr)\,d\sigma(\theta),
\]
where $\mathrm{Hess}_y(u|_{\pa M})$ is the \textup{(}intrinsic\textup{)} Hessian of $u|_{\pa M}$ at its critical point $y$ and $d\sigma$ is the normalized arc length. The left-hand side depends neither on $\rho$ nor on $G$.
\end{proposition}
\begin{proof}
We check that the hypotheses suffice for the two ingredients. Proposition~\ref{prop:margin} uses $G$ only near $f(\ol\D)$: in its proof $G$ enters through local affine charts at the points $G(f(\xi))$, $\xi\in\ol\D$, where it is required to be a holomorphic immersion, smooth up to $\pa M$. The field $V$ is smooth on $\ol\D$ by \ref{F:leaves}. Lemma~\ref{lem:peaking} uses $G$ only near a point $y\in f(\pa\D)$, where it must flatten the fibers of $\rho$; it uses $\rho$ through its continuity at $y$ and its $C^2$ regularity near $y$, and its remainder is uniform in $\theta$. Thus the margin $m$ is harmonic on $\D$ and continuous on $\ol\D$. By the mean value property, $m(0)=\int_{\pa\D}m\,d\sigma$, and $m(0)=D^2\kob_p^2(v)(h,h)$. For $|\theta|=1$, $m(\theta)$ is the real Hessian of the defining function $\tau_p\circ G^{-1}-1$ of $G(\pa M)$ on the complex tangent vector $G'V(\theta)$, i.e.\ $2A(w,\bar w)+2\mathrm{Re}\,B(w,w)$ with $w=G'V(\theta)$. By Lemma~\ref{lem:peaking}, along the real curve $\sigma\mapsto z(\sigma)$, $\sigma\in\R$, in $G(\pa M)$ (the surface of the lemma restricted to real $t=\sigma$, so $z'(0)=w$), one has $u(G^{-1}z(\sigma))=\sigma^2\bigl(A(w,\bar w)+\mathrm{Re}\,B(w,w)\bigr)+O(\sigma^3)$. Hence $m(\theta)=\mathrm{Hess}_{f(\theta)}(u|_{\pa M})(V(\theta),V(\theta))$.
\end{proof}

The formula compares the averaged positivity expressed by (Hp2) with the pointwise positivity expressed by (L3):

\begin{remark}\label{rem:pang}
(1) By Lemma~\ref{lem:gauss}, (Hp2) at $(p,v)$ is the positivity of the left-hand side of Proposition~\ref{prop:mean} for all $h\ne0$, i.e.\ of the \emph{average} over the boundary circle of the transversal Hessian of the peak function on the Jacobi fields $V$. Quadratic peaking (L3) along $f$ is the positivity of the \emph{integrand} at every point of the circle (Remark~\ref{rem:hessian}). The average depends neither on the left inverse nor on the chart; the integrand depends on both.

(2) Proposition~\ref{prop:mean} also gives a quantitative form of this comparison. If $\rho$ peaks quadratically along $f$ with constant $c$, then $\mathrm{Hess}_{f(\theta)}(u|_{\pa M})(X,X)\ge c'|X|^2$ for complex tangent $X$, where $c'>0$ depends on the leaf $f$: on its peaking constant $c$, on the smooth metric on $\ol M$ used in $\dist$, and on the constants comparing $\dist(\cdot,f(\pa\D))$ with $|t|$ along the surfaces $\{z_\theta(t)\}$ of Lemma~\ref{lem:peaking}, which depend on $f$, $\rho$ and $G$ near $f(\pa\D)$. Hence
\[
D^2\kob_p^2(v)(h,h)\ \ge\ c'\int_{\pa\D}|V(\theta)|^2\,d\sigma(\theta) ,
\]
a lower bound for the convexity of the indicatrix at $v$ in terms of the peaking of a single left inverse. Notice that this is an estimate for one leaf, which is uniform over a family of leaves only if these constants are.

(3) Proposition~\ref{prop:mean} should be compared with the work of Pang \cite{Pan93}, who studied the second variation of the extremal problem for the Kobayashi metric along an extremal disc, a quadratic form on holomorphic fields along $f$ whose coercivity governs the regularity and stability of extremal discs. Proposition~\ref{prop:mean} has the same structure, restricted to the Jacobi fields $V$: an average over the boundary circle of a quadratic expression in the Levi form and the complex bilinear Hessian. It would be natural to compare the two precisely, and in particular to understand whether coercivity of the full second variation along $f$ is equivalent to the existence of a quadratically peaking left inverse defined near $f(\ol\D)$. We do not address this question here.

(4) Finally, let us explain why the proof uses the pointwise condition (L3) rather than an averaged one. There are three reasons.
\begin{enumerate}[label=(\alph*),leftmargin=*]
\item The minimum principle needs pointwise information. In Corollary~\ref{cor:propagation}, positivity of the margin $m$ on all of $\D$, i.e.\ strong linear convexity of the images of all the level sets $S_p(r)$, follows from positivity of $m$ at every boundary point. Averaged positivity controls only $m(0)$: it gives the convexity of the indicatrix but not that of the intermediate level sets.
\item The pointwise conditions on the different leaves are coherent: in a linear retraction system the left inverses are defined on all of $M$, and their fibers are flat in one structure (L2). Thus the pointwise inequalities supplied by (L3) on the different boundary circles assemble into the single inequality $\beta_G<1$ on $\pa M$ for one map $G$, which is what Proposition~\ref{prop:criterion} needs. An averaged condition on each leaf carries no such coherence.
\item Condition (L3) is elementary and visibly invariant, since it is an inequality between $1-|\rho_f|^2$ and the squared distance to a circle, on a neighbourhood of the circle in $\pa M$. It is invariant under biholomorphisms extending to the closures, and can be checked directly on a given retraction.
\end{enumerate}
On the other hand, (L3) presupposes a retraction and a chart, i.e.\ a choice, whereas (Hp2) is intrinsic to the Kobayashi geometry. This is why both appear in Theorem~\ref{thm:main}: (Hp2) is the intrinsic averaged condition, and (L3) is a coherent pointwise strengthening.
\end{remark}

\subsection*{The Carath\'eodory metric}
Let $\gamma_M(x;v)=\sup\{|dh_x(v)|:\ h:M\to\D\text{ holomorphic},\ h(x)=0\}$ be the Carath\'eodory--Reiffen metric and $c_M$ the Carath\'eodory distance \cite{JP13}. We recall that $\gamma_M\le\kob_M$ and $c_M\le k_M$.

\begin{proposition}\label{prop:cara}
Let $x$ be a center, $v\in\pa I_x$ and $f=f_{x,v}$. Then $f$ has a holomorphic left inverse if and only if $\gamma_M(x;v)=\kob_M(x;v)$ $(=1)$. In this case the left inverses of $f$ are exactly the holomorphic maps $h:M\to\D$ with $h(x)=0$ and $dh_x(v)=1$, i.e.\ the normalized Carath\'eodory extremal functions for $(x,v)$. Consequently, under \textup{(Hp1)}, every disc of $\F$ has a holomorphic left inverse if and only if $\gamma_M\equiv\kob_M$ on $TM$. In that case $c_M=k_M=l_M$ on $M\times M$, every disc of $\F$ is a complex geodesic, and $\tau_p=\tanh^2k_M(p,\cdot)$ for every $p$.
\end{proposition}
\begin{proof}
By \ref{F:ind}, $\kob_M(x;v)=\kob_x(v)=1$. If $\rho$ is a left inverse of $f$, then $\rho(x)=0$ and $d\rho_x(v)=(\rho\circ f)'(0)=1$, so $1\le\gamma_M(x;v)\le\kob_M(x;v)=1$. Conversely, if $\gamma_M(x;v)=1$, Montel's theorem gives a holomorphic $h:M\to\ol\D$ with $h(x)=0$ and $|dh_x(v)|=1$. By the maximum principle $h$ maps into $\D$, since it is not constant. After a rotation, $dh_x(v)=1$. Then $h\circ f:\D\to\D$ fixes $0$ with derivative $1$, so $h\circ f=\mathrm{id}$ by the Schwarz lemma. The same argument shows that every normalized extremal function is a left inverse, and conversely. Under (Hp1) every $(x,w)$ with $w\ne0$ is a positive multiple of $(x,v)$ with $v\in\pa I_x$, every $f\in\F$ is of the form $f_{x,v}\circ\phi$ with $\phi\in\Aut(\D)$, and a left inverse of $f_{x,v}$ gives one of $f_{x,v}\circ\phi$; both metrics are homogeneous.
For the last statement, let $x,y\in M$. By (Hp1) and \ref{F:leaves}, $y=f(\zeta)$ for a leaf $f$ of $\tau_x$. If $\rho$ is a left inverse of $f$, then for $\zeta,\eta\in\D$
\[
k_\D(\zeta,\eta)=k_\D\bigl(\rho(f(\zeta)),\rho(f(\eta))\bigr)\le c_M(f(\zeta),f(\eta))\le k_M(f(\zeta),f(\eta))\le l_M(f(\zeta),f(\eta))\le k_\D(\zeta,\eta),
\]
where the last inequality uses the disc $f\circ\phi$ with $\phi\in\Aut(\D)$, $\phi(0)=\zeta$. Therefore all these quantities are equal. With $\eta=0$ this gives $c_M(x,y)=k_M(x,y)=l_M(x,y)$, and $f$ is a complex geodesic. The identity $\tau_x=\tanh^2k_M(x,\cdot)$ then follows from \ref{F:kob}.
\end{proof}

\begin{remark}\label{rem:cara}
Hypothesis (Hp3) can be rephrased in terms of Carath\'eodory extremal functions: by Proposition~\ref{prop:cara}, the existence part of (L1) is the purely metric condition $\gamma_M=\kob_M$. Then (Hp3) reads: \emph{$\gamma_M=\kob_M$, and the normalized Carath\'eodory extremal functions of the pairs $(f(0),f'(0))$, $f\in\F$, admit a selection satisfying \textup{(L1)--(L4)}}: equivariant submersions with connected fibers and boundary regularity, fibers flat in one structure, quadratic peaking, and incidence of lines. These remaining conditions concern the \emph{selection} and are not properties of $\gamma_M$ or $c_M$. Example~\ref{ex:shear} shows that the metrics do not determine the selection: biholomorphic domains have the same Carath\'eodory geometry, and the ball carries two linear retraction systems with different fibers. There are partial links, but only one-sided: for instance, $k_\D(0,\rho_f(y))\le c_M(f(0),y)$, so the boundary behaviour of $c_M$ bounds $|\rho_f|$ from one side only, and does not give (L3).
\end{remark}

\begin{remark}\label{rem:lempert}
Under (Hp1), every complex geodesic $g$ with $g(0)=x$ lies in $\F$: since $k_\D(0,\zeta)=k_M(x,g(\zeta))\le l_M(x,g(\zeta))\le k_\D(0,\zeta)$, $g$ is extremal for $l_M(x,g(\zeta))$, and \ref{F:kob} applies. If the discs of $\F$ have holomorphic left inverses, then by Proposition~\ref{prop:cara} they are complex geodesics, so $\F$ is the set of all complex geodesics, and $M$ is a \emph{Lempert domain} in the sense of \cite{NZ26} (taut, with $c_M=l_M$). If $I_x$ is strictly convex, as under (Hp2), $M$ has the \emph{uniqueness property of right inverses} at $x$ \cite{CZ24,NZ26}: a holomorphic $\rho:M\to\D$ is a left inverse of at most one complex geodesic $g$ with $g(0)=x$. Indeed, if $\rho\circ f=\mathrm{id}_\D$ with $f=f_{x,v}$, then $d\rho_x=\alpha_f(0)=\pa\kob_x^2(v)$ (Lemmas~\ref{lem:dual} and \ref{lem:leftinv-diff}), and by strict convexity $v$ is the only point of $\ol{I_x}$ where $\mathrm{Re}\langle\cdot,\pa\kob_x^2(v)\rangle$ attains its maximum $1$ (as in the proof of Lemma~\ref{lem:gauss}); a second right inverse $g$ with $g(0)=x$ is a complex geodesic, so $g=f_{x,w}$ by the first part, and $d\rho_x(w)=1$, so $w=v$ and $g=f$.

Consequently, the fibers of left inverses are supporting hypersurfaces of the balls $B_x(r)$, an intrinsic form of Lemma~\ref{lem:Cconvex}(c) (compare \cite[Prop.~16]{NZ26}): for a leaf $f$ of $\tau_x$, a left inverse $\rho$ of $f$, and $|\zeta|=r<1$,
\[
\rho^{-1}(\zeta)\cap\ol{B_x(r)}=\{f(\zeta)\}.
\]
By Lemma~\ref{lem:leftinv-diff}, $\tau_x\ge|\rho|^2=r^2$ on $\rho^{-1}(\zeta)$. If $\rho(z)=\zeta$ and $\tau_x(z)=r^2$, write $z=f_{x,w}(\zeta')$ with $|\zeta'|=r$ \ref{F:leaves}. By the Schwarz lemma $\rho\circ f_{x,w}$ is a rotation $\eta\mapsto e^{i\theta}\eta$, so $g=f_{x,e^{-i\theta}w}$ satisfies $\rho\circ g=\mathrm{id}_\D$; hence $g=f$ and $z=g(\zeta)=f(\zeta)$.
\end{remark}

\begin{remark}\label{rem:slc}
For strongly linearly convex domains the conditions of (Hp3) are automatic, and for $\C$-convex domains with affine fibers they reduce to a boundary condition; moreover, quadratic peaking on all of $\pa M$ is a consequence of (Hp1)--(Hp3): if $M$ is strongly linearly convex, Lempert's left inverses form a linear retraction system with the identity as linearizing chart (\S\ref{sec:proof}). For domains that are only weakly linearly convex, the conditions of Definition~\ref{def:system} are not automatic: one needs centers, the discs of $\F$ and global retractions with the regularity of (L1). Suppose that $M$ is $\C$-convex and satisfies (Hp1), and that every $f\in\F$ has a left inverse $\rho_f$ satisfying (L1) whose fibers are affine hyperplane sections of $M$. Then (L2) holds with the identity as chart. (L4) holds because the lines of the system are components of sets $L\cap M$, which are connected, with closures in $L\cap\ol M$. We claim that (L3) holds for $\rho_f$ if and only if $\beta_{\rm id}<1$ on $f(\pa\D)$, and that in this case $\rho_f$ peaks quadratically on all of $\pa M$: $|\rho_f|<1$ on $\pa M\setminus f(\pa\D)$, and $1-|\rho_f|^2\ge c\dist(\cdot,f(\pa\D))^2$ on $\pa M$ for some $c>0$.
\begin{itemize}
\item By Lemma~\ref{lem:peaking} with $G=\mathrm{id}$, (L3) holds if and only if $\beta_{\rm id}<1$ on $f(\pa\D)$.
\item Assume $\beta_{\rm id}<1$ on $f(\pa\D)$; we show $|\rho_f|<1$ on $\pa M\setminus f(\pa\D)$. By Lemma~\ref{lem:leftinv-diff}, the fiber of $\rho_f$ over $\zeta\in\D$ lies in the affine hyperplane $P_\zeta=f(\zeta)+\ker\alpha_f(\zeta)$, and $P_\zeta$ depends continuously on $\zeta\in\ol\D$. Let $z\in\pa M$ with $\rho_f(z)=\theta$, $|\theta|=1$, and take $z_k\in M$, $z_k\to z$. Then $\rho_f(z_k)\to\theta$ by continuity, and $z_k\in P_{\rho_f(z_k)}$, so $z\in P_\theta$. By Lemma~\ref{lem:dual}, $\ker\alpha_f(\theta)=\ker\pa\tau_p(f(\theta))$ is the complex tangent space of $\pa M$ at $f(\theta)$, so $P_\theta$ is the complex tangent hyperplane there. Since $M$ is $\C$-convex and $\pa M$ is strongly linearly convex at $f(\theta)$, Lemma~\ref{lem:Cconvex}(c) gives $P_\theta\cap\ol M=\{f(\theta)\}$, hence $z=f(\theta)$.
\item By compactness, $1-|\rho_f|^2$ is bounded below by a positive constant on $\pa M$ away from a neighbourhood of $f(\pa\D)$, where $\dist(\cdot,f(\pa\D))$ is bounded. Together with the estimate near the circle, this gives the quadratic estimate on all of $\pa M$.
\end{itemize}
Therefore (L3) fails exactly for the discs whose boundary circles meet the degenerate boundary points.

We finally show that global peaking is a consequence of \textup{(Hp1)}--\textup{(Hp3)}. Let $M$ satisfy \textup{(Hp1)}--\textup{(Hp3)}, and let $G$ be the realization given by the proof of Theorem~\ref{thm:main}, after a projective transformation, so that $D=G(M)$ is strongly linearly convex and $G$ is a diffeomorphism of $\ol M$ onto $\ol D$. The discs $G\circ f$ are leaves of the centers of $D$, and $\rho_f\circ G^{-1}$ is a left inverse of $G\circ f$ satisfying (L1). By Proposition~\ref{prop:develop}(b) its fibers are components of sets $P\cap D$, $P$ an affine hyperplane, and $P\cap D$ is connected by $\C$-convexity; so they are affine hyperplane sections of $D$. Since $\pa D$ is strongly linearly convex, the last two items above apply to $D$ and give $|\rho_f|<1$ on $\pa M\setminus f(\pa\D)$ and $1-|\rho_f\circ G^{-1}|^2\ge c\dist(\cdot,G(f(\pa\D)))^2$ on $\pa D$. By Lemma~\ref{lem:bilip}, $1-|\rho_f|^2\ge c'\dist(\cdot,f(\pa\D))^2$ on $\pa M$. Thus, under (Hp1) and (Hp2), a system satisfying (L1)--(L4), with the local condition (L3), peaks quadratically on all of $\pa M$, and requiring the global estimate in (L3) would not change the class of linear retraction systems.
\end{remark}

\section{Circular representations and a moduli form of the criterion}\label{sec:circular}
The developing map $G$ is holomorphic and does not depend on a center, whereas the circular representation $\Psi_p$ of \ref{F:leaves} depends on $p$ and is holomorphic only when $M$ is biholomorphic to a circular domain centered at $p$ \cite{Pat85}. Once $G$ is a realization, they are related as follows.

\begin{proposition}\label{prop:circ-identity}
Let $p$ be a center of $M$, let $G:M\to D$ be a biholomorphism onto a smoothly bounded strongly linearly convex domain $D\subset\C^n$, and let $q=G(p)$. Then $dG_p(I_p)=I^D_q$ and
\[
G\circ\Psi_p=\Psi^D_q\circ dG_p\qquad\text{on the blow-up of }I_p\text{ at }0,
\]
that is, $G=\Psi^D_q\circ dG_p\circ\Psi_p^{-1}$ on $M\setminus\{p\}$. The right-hand side extends to a diffeomorphism of the blow-up of $\ol M$ at $p$ onto the blow-up of $\ol D$ at $q$, smooth up to the boundary. Hence $G$ extends to a $C^\infty$ diffeomorphism of $\ol M$ onto $\ol D$, and the two identities hold on $\ol M\setminus\{p\}$ and on the blow-up of $\ol{I_p}$ at $0$.
\end{proposition}
\begin{proof}
$G$ is a Kobayashi isometry, so $dG_p(I_p)=I^D_q$ by \ref{F:ind}. By \ref{F:green}, $\frac12\log\tau_p$ and $\frac12\log\tau^D_q$ are the pluricomplex Green functions of $M$ and $D$ with poles at $p$ and $q$. Pluricomplex Green functions are invariant under biholomorphisms, directly from their definition as upper envelopes of negative plurisubharmonic functions with a logarithmic pole, so $\tau^D_q\circ G=\tau_p$. No boundary regularity of $G$ is used. For $v\in\pa I_p$, $G\circ f_{p,v}$ is therefore a disc through $q$ with derivative $dG_pv\in\pa I^D_q$, extremal for $\kob_D$ at $(q,dG_pv)$. By the uniqueness in \cite[Thm.~2.2]{Pat87}, $G\circ f_{p,v}=f^D_{q,dG_pv}$, i.e.\ $G(\Psi_p(\zeta v))=\Psi^D_q(\zeta\,dG_pv)$ for $\zeta\in\D$ and $v\in\pa I_p$. This is the identity on the blow-up of $I_p$, and hence the formula for $G$ on $M\setminus\{p\}$.

Only now do we pass to the boundary. By \ref{F:leaves}, $\Psi_p$ and $\Psi^D_q$ are diffeomorphisms of the blow-ups of the closures, smooth up to the boundary, and $dG_p$ is a linear isomorphism of $\ol{I_p}$ onto $\ol{I^D_q}$. Hence $H=\Psi^D_q\circ dG_p\circ\Psi_p^{-1}$ is a diffeomorphism of the blow-up of $\ol M$ at $p$ onto the blow-up of $\ol D$ at $q$, smooth up to the boundary, and $H=G$ on $M\setminus\{p\}$. Define $G$ on $\pa M$ by $H$. The resulting map is smooth on $\ol M\setminus\{p\}$, is holomorphic near $p$, and is bijective since $H$ is; so it is a $C^\infty$ diffeomorphism of $\ol M$ onto $\ol D$. By continuity, the identities extend to the closures.
\end{proof}

We point out two consequences of Proposition~\ref{prop:circ-identity}. First, for a fixed target $D$, a realization $M\to D$ is determined by its $1$-jet at one point: two realizations $G,G':M\to D$ with $G(p)=G'(p)$ and $dG_p=dG'_p$ coincide. The target matters, since the formula involves $\Psi^D_q$. In Example~\ref{ex:shear}, the identity and $\Phi_\varepsilon$ are realizations of the ball onto different domains with the same $1$-jet at $0$. Second, the change-of-center maps $\Theta_{p,p'}=\Psi_{p'}^{-1}\circ\Psi_p$, which are intrinsic to the Monge--Amp\`ere structure, satisfy $\Theta_{p,p'}=(dG_{p'})^{-1}\circ\Theta^D_{q,q'}\circ dG_p$ with $q'=G(p')$. Thus they are linearly conjugate to those of a strongly linearly convex domain.

We conclude this section with a moduli form of Proposition~\ref{prop:criterion}. Let $p$ be a center and $J_p=\Psi_p^*J_M$ the complex structure transported to $\ol{I_p}\setminus\{0\}$. By \cite{PS10}, $J_p$ is the deformation of the standard structure of $I_p\subset T_pM$ described by the modular data of $M$ at $p$; the level sets of $\tau_p$ become the circular sets $r\,\pa I_p$, and the leaves the radial discs. $\Psi_p$ extends to a homeomorphism $\ol{I_p}\to\ol M$ with $0\mapsto p$. Therefore $G\mapsto E=G\circ\Psi_p$ identifies $\G(M)$ with the maps $E:\ol{I_p}\to\C\Pro^n$ that are $J_p$-holomorphic and for which $E\circ\Psi_p^{-1}$ extends to an element of $\G(M)$. It identifies lines of $G$ with the components of $E^{-1}(L)\cap I_p$, and $\beta_G\circ\Psi_p$ with the boundary ratio $\beta_E$ of $E(\pa I_p)$. Proposition~\ref{prop:criterion} and its converse (\S\ref{sec:proof}, with $E=\Psi^D_q\circ dG_p$) then give:

\begin{corollary}\label{cor:moduli}
$M$ is realizable if and only if, for one \textup{(}equivalently every\textup{)} center $p$, there is a $J_p$-holomorphic $E:\ol{I_p}\to\C\Pro^n$ as above with $\beta_E<1$ on $\pa I_p$, such that the closures of two distinct components of the sets $E^{-1}(L)\cap I_p$, $L$ a projective line, meet in at most one point.
\end{corollary}

The condition is posed on a fixed model, the indicatrix $I_p$; the manifold enters only through the pair $(I_p,J_p)$, i.e.\ through the modular data. The rescaled balls $B_p(r)$ give a canonical path in moduli space at $p$, from the circular model ($r\to0$) to $M$ ($r=1$). The continuity argument of \S\ref{sec:criterion} is a continuity method along this path, performed inside a single global map $E$.

\begin{remark}
Corollary~\ref{cor:moduli}, like Proposition~\ref{prop:criterion}, is a criterion in terms of a map. Theorem~\ref{thm:onecenter} is its counterpart in terms of retractions: it also uses a single center, and the map is produced by the fibers of the left inverses of the leaves of $p$. In the model, these leaves are the radial discs of $I_p$.
\end{remark}

\section{Rigidity: circular domains and the ball}\label{sec:rigidity}
Circularity is detected by Monge--Amp\`ere data: a manifold of circular type is biholomorphic to a circular domain centered at $p$ if and only if the Monge--Amp\`ere foliation of $\tau_p$ is holomorphic \cite{Pat85}, and holomorphy at two distinct centers characterizes the ball \cite{Pat84}, \cite[Corollary~3.7]{AP92}. Here circularity is detected through a linear retraction system, by the hyperplanes containing the fibers along the leaves of one center.

Throughout this section we use the following notation. Let $M\subset\C^n$ be a domain of circular type with center $0$, let $I=I_0$ be its indicatrix, $h=\kob_0$ the Minkowski functional of $I$, $\tau_o=h^2$, and $f_w(\zeta)=\Psi_0(\zeta w)$, $w\in\pa I$, the leaves through $0$ \ref{F:leaves}. For $w\in\pa I$ put $\ell_w=\pa\tau_o(w)$ and $H_w=\ker\ell_w$, the complex tangent space of $\pa I$ at $w$. Since $\tau_o$ is $(1,1)$-homogeneous, $\ell_w(w)=1$ and $\pa\tau_o(\zeta w)=\bar\zeta\ell_w$; by Lemma~\ref{lem:dual}, $\alpha_{f_w}(0)=\ell_w$. On $H_w$ let $L(u,\bar v)=\sum\pa_j\pa_{\bar k}\tau_o(w)u_j\bar v_k$ and $B(u,v)=\sum\pa_j\pa_k\tau_o(w)u_jv_k$, and let $\beta_I=\max_{w}\max_{0\ne u\in H_w}|B(u,u)|/L(u,\bar u)$. Thus $\beta_I<1$ if and only if $\pa I$ is strongly linearly convex, which holds under (Hp2). For a leaf $f$ we call
\[
P_\zeta(f)=f(\zeta)+\ker\alpha_f(\zeta)\qquad(\zeta\in\D)
\]
its \emph{dual hyperplanes}. By Lemma~\ref{lem:leftinv-diff} the fiber through $f(\zeta)$ of any left inverse of $f$ is tangent to $P_\zeta(f)$; for Lempert's left inverses of a strongly linearly convex domain, it is $P_\zeta(f)\cap M$ \ref{S:retract}.

\begin{theorem}\label{thm:affine}
Let $M\subset\C^n$ be a domain of circular type with center $0$ and $\beta_I<1$. If for every leaf $f$ through $0$ the hyperplanes $P_\zeta(f)$, $\zeta\in\D$, are parallel, then $\Psi_0=\mathrm{id}$; in particular $M=I$.
\end{theorem}

Conversely, for a complete circular strongly convex $I$, $\ell_w$ is a left inverse of $\zeta\mapsto\zeta w$ with affine fibers, so $\alpha_{f_w}\equiv\ell_w$ and the dual hyperplanes are parallel. The proof relies on an integral identity on $\pa I$. Let $\theta=\mathrm{Im}\,\pa\tau_o|_{\pa I}$, so that $d\theta=i\pa\bar\pa\tau_o|_{\pa I}$, $dV=\theta\wedge(d\theta)^{n-1}$, and let $T=\sum_j(iz_j\pa_j-i\bar z_j\pa_{\bar j})$ generate the rotations $z\mapsto e^{it}z$. Forms on $H$ are measured with $L$.

\begin{lemma}\label{lem:identity}
For every smooth function $u$ near $\pa I$,
\[
\int_{\pa I}\bigl(|\bar\pa_bu|^2-|\pa_bu|^2\bigr)\,dV=i(n-1)\int_{\pa I}\bar u\,Tu\,dV .
\]
\end{lemma}

\begin{proof}
Let $n'=n-1$. On $\pa I$, $d\tau_o=0$ gives $\pa\tau_o=i\theta$; Euler's relation gives $\theta(T)=1$, and $\ker\theta=H$. With $Eu=\sum z_ju_j$ and $\bar Eu=\sum\bar z_ju_{\bar j}$ we have $Tu=i(Eu-\bar Eu)$ and, on $\pa I$, $\pa u=\pa_bu+iEu\,\theta$, $\bar\pa u=\bar\pa_bu-i\bar Eu\,\theta$. On $H$, $n'(i\alpha\wedge\bar\alpha)\wedge(d\theta)^{n'-1}=|\alpha|^2(d\theta)^{n'}$ for $(1,0)$-forms $\alpha$, and $n'\omega\wedge(d\theta)^{n'-1}=(\mathrm{tr}_L\omega)(d\theta)^{n'}$ for $(1,1)$-forms $\omega$. Apply Stokes' theorem to $\eta_1=\bar u\,\pa u\wedge\theta\wedge(d\theta)^{n'-1}$. As $\theta$ kills $\theta$-components and forms of type $(p,q)$ on $H$ with $p>n'$ vanish, the three terms of $d\eta_1$ are $\frac{i}{n'}|\pa_bu|^2dV$, $\frac{i}{n'}\bar u\,\square u\,dV$ with $\square u=\mathrm{tr}_L(i\pa\bar\pa u|_H)$, and $-i\bar u\,Eu\,dV$. The form $\eta_2=\bar u\,\bar\pa u\wedge\theta\wedge(d\theta)^{n'-1}$ gives in the same way $-\frac{i}{n'}|\bar\pa_bu|^2dV$, $-\frac{i}{n'}\bar u\,\square u\,dV$ and $i\bar u\,\bar Eu\,dV$. Hence
\[
\tfrac1{n'}\textstyle\int|\pa_bu|^2+\tfrac1{n'}\int\bar u\square u=\int\bar uEu,\qquad \tfrac1{n'}\int|\bar\pa_bu|^2+\tfrac1{n'}\int\bar u\square u=\int\bar u\bar Eu ,
\]
and subtracting, $\int(|\bar\pa_bu|^2-|\pa_bu|^2)=n'\int\bar u(\bar Eu-Eu)=i\,n'\int\bar u\,Tu$.
\end{proof}

\begin{proof}[Proof of Theorem~\textup{\ref{thm:affine}}]
\emph{Expansion.} By \ref{F:leaves}, $(\zeta,w)\mapsto f_w(\zeta)$ is smooth on $\ol\D\times\pa I$ and holomorphic in $\zeta$, so $f_w(\zeta)=\zeta w+\sum_{m\ge2}c_m(w)\zeta^m$, and $f_{e^{it}w}(\zeta)=f_w(e^{it}\zeta)$ gives $c_m(e^{it}w)=e^{imt}c_m(w)$. Hence $C_m(z)=h(z)^mc_m(z/h(z))$ satisfies $C_m(\lambda z)=\lambda^mC_m(z)$ for $\lambda\in\C^*$, $\Psi_0=\mathrm{id}+\sum_{m\ge2}C_m$, and for $X\in\C^n$
\begin{equation}\label{eq:rig-scaling}
\pa_XC_m(\zeta w)=\zeta^{m-1}\pa_XC_m(w),\qquad \pa_{\bar X}C_m(\zeta w)=\zeta^m\bar\zeta^{-1}\pa_{\bar X}C_m(w),\qquad \pa_{\bar w}C_m(w)=0 .
\end{equation}
By Cauchy's formula on $|\zeta|=1$, $c_m$ and its first derivatives are bounded independently of $m$; so for $|\zeta|\le\frac12$ the series for $\pa_X\Psi_0(\zeta w)$ and $\pa_{\bar X}\Psi_0(\zeta w)$, truncated after the terms of weight $m$, have remainders $O(|\zeta|^m)$, uniformly in $w$.

\emph{The basic identity.} By hypothesis and Lemma~\ref{lem:dual}, $\alpha_{f_w}(\zeta)=g_w(\zeta)\ell_w$ with $g_w=1+\sum_{j\ge1}g_j(w)\zeta^j$ holomorphic. Differentiating $\tau_0\circ\Psi_0=\tau_o$ \ref{F:leaves} along $\pa_X$ at $\zeta w$, and using $\pa\tau_0(f_w(\zeta))=\bar\zeta\alpha_{f_w}(\zeta)$:
\begin{equation}\label{eq:rig-basic}
\bar\zeta\,g_w(\zeta)\,\ell_w\bigl(\pa_X\Psi_0(\zeta w)\bigr)+\ol{\bar\zeta\,g_w(\zeta)\,\ell_w\bigl(\pa_{\bar X}\Psi_0(\zeta w)\bigr)}=\bar\zeta\,\ell_w(X)\qquad(X\in\C^n).
\end{equation}

\emph{Induction.} We prove for $m\ge2$: $\mathrm{P}(m)$: $C_2=\dots=C_{m-1}=0$ and $g_1=\dots=g_{m-2}=0$. Assume $\mathrm{P}(m)$, which is empty for $m=2$. Insert the expansions in \eqref{eq:rig-basic}, subtract $\bar\zeta\ell_w(X)$ and divide by $r^m$, $\zeta=re^{it}$: for fixed $w$ and $X$,
\[
e^{i(m-2)t}\bigl[g_{m-1}(w)\ell_w(X)+\ell_w(\pa_XC_m(w))\bigr]+e^{-imt}\,\ol{\ell_w(\pa_{\bar X}C_m(w))}=O(r).
\]
Integrating against $e^{-i(m-2)t}$ and $e^{imt}$ and letting $r\to0$ (note $m-2\ne-m$),
\begin{equation}\label{eq:rig-ab}
g_{m-1}(w)\ell_w(X)+\ell_w(\pa_XC_m(w))=0,\qquad \ell_w(\pa_{\bar X}C_m(w))=0\qquad(X\in\C^n).
\end{equation}
The second equation holds without the hypothesis; the hypothesis enters through the first for $X=u\in H_w$: $\ell_w(\pa_uC_m(w))=0$. Write $C_m(z)=a(z)z+k(z)$ with $a=\pa\tau_o(C_m)/\tau_o$ and $k(z)\in\ker\pa\tau_o(z)$; then $a(\lambda z)=\lambda^{m-1}a(z)$. Differentiating $\pa\tau_o(z)(k(z))\equiv0$ along $u$ and $\bar u$, $u\in H_w$, gives $\ell_w(\pa_uk)=-B(u,k)$ and $\ell_w(\pa_{\bar u}k)=-L(k,\bar u)$. Thus \eqref{eq:rig-ab} for $X=u\in H_w$ reads
\begin{equation}\label{eq:rig-system}
\pa_ua(w)=B\bigl(u,k(w)\bigr),\qquad \pa_{\bar u}a(w)=L\bigl(k(w),\bar u\bigr)\qquad(u\in H_w).
\end{equation}
These are tangential derivatives on $\pa I$: $\bar\pa_ba$ determines $k$ through $L$, and $\pa_ba=B(\cdot,k)$. Since $\sup_{|u|=|v|=1}|B(u,v)|=\sup_{|u|=1}|B(u,u)|$ for a symmetric bilinear form, $|\pa_ba|\le\beta_I|k|=\beta_I|\bar\pa_ba|$ pointwise. As $Ta=i(m-1)a$, Lemma~\ref{lem:identity} gives
\[
0\le(1-\beta_I^2)\int_{\pa I}|\bar\pa_ba|^2\le\int_{\pa I}\bigl(|\bar\pa_ba|^2-|\pa_ba|^2\bigr)=-(n-1)(m-1)\int_{\pa I}|a|^2\le0 .
\]
Hence $a=0$, then $k=0$ by \eqref{eq:rig-system}, so $C_m=0$; and \eqref{eq:rig-ab} with $X=w$ gives $g_{m-1}=-m\,a(w)=0$. This is $\mathrm{P}(m+1)$. Therefore all $c_m$ vanish, $f_w(\zeta)=\zeta w$, $\Psi_0=\mathrm{id}$ and $M=I$.
\end{proof}

\begin{remark}\label{rem:affine}
(1) Theorem~\ref{thm:affine} has a dual form. The dual point of $P_\zeta(f)$ in $\C\Pro^{n*}$ is $[\Lambda_f(\zeta)]$, $\Lambda_f=(-e_f,\alpha_f)$ with $e_f=\langle f,\alpha_f\rangle$, a holomorphic \emph{dual disc}. The hypothesis of Theorem~\ref{thm:affine} says that the dual discs of the leaves through $0$ lie in lines through the dual point of the hyperplane at infinity. This is dual to ``the leaves lie in lines through $0$'', which is not sufficient: for $\Phi(z)=z(1+\lambda(z))$ with $\lambda$ a small non-zero linear form, $\Phi(I)$ has leaves $\zeta(1+\zeta\lambda(w))w$ in the lines $\C w$, but $d\Phi_{\zeta w}(H_w)$ depends on $\zeta$.

(2) The induction can be read in terms of modular data and of vanishing theorems. The Beltrami coefficient $-(\pa\Psi_0)^{-1}\bar\pa\Psi_0$ of $J_0=\Psi_0^*J_M$ starts, under $\mathrm P(m)$, with $-\bar\pa C_m$; the induction is an induction on the Bland--Duchamp invariants $\varphi^{(m-1)}$ of \cite{PS15}, the invariant $\varphi^{(0)}$ being encoded by $I$. Lemma~\ref{lem:identity} is the scalar form of the Bochner--Kodaira--Nakano identity (Kohn's basic identity for $\bar\pa_b$) on the circle bundle $\pa I\to\C\Pro^{n-1}$, where functions of weight $k$ are sections of $\mathcal O(k)$. The inequality $|\pa_ba|\le\beta_I|\bar\pa_ba|$ says that $\bar a$, a section of $\mathcal O(-(m-1))$, is almost holomorphic; each step of the induction is a vanishing argument for this negative bundle, with $\bar\pa_b$ perturbed by a Beltrami coefficient of norm $\le\beta_I<1$.
\end{remark}

We now turn to the projective form. Theorem~\ref{thm:affine} depends on the affine chart. Its invariant form allows a common vertex hyperplane anywhere outside $\ol M$. In $\C\Pro^n$, the hyperplanes $P_\zeta(f)$ form a \emph{pencil} if they contain a common $(n-2)$-plane, the \emph{vertex}; in $\C\Pro^2$, a common point.

\begin{proposition}\label{prop:pencil}
Let $M$ be as in Theorem~\textup{\ref{thm:affine}} and $\alpha_{f_w}(\zeta)=\ell_w+\sum_{j\ge1}\alpha_j(w)\zeta^j$.
\begin{enumerate}[label=\textup{(\alph*)}]
\item The hyperplanes $P_\zeta(f_w)$ form a pencil if and only if $\alpha_{f_w}(\zeta)|_{H_w}=e_{f_w}(\zeta)\,\alpha_1(w)|_{H_w}$ for $\zeta\in\D$.
\item If this holds for all $w$, the vertices lie in one hyperplane $\Pi$ if and only if there is $\gamma\in(\C^n)^*$ with $\alpha_1(w)|_{H_w}=\gamma|_{H_w}$ for all $w$, if and only if $C_2(z)=-\gamma(z)z$. Then $\Pi=\{\gamma=1\}$.
\end{enumerate}
\end{proposition}

\begin{proof}
(a) $e_{f_w}(0)=0$ and $e_{f_w}'(0)=\ell_w(w)=1$, so $\Lambda(0)=(0,\ell_w)$ and $\Lambda'(0)=(-1,\alpha_1(w))$ are independent, and the dual disc lies in a line if and only if $\Lambda=A\,(0,\ell_w)+B\,(-1,\alpha_1(w))$. Comparing components, $B=e_{f_w}$ and $\alpha_{f_w}-e_{f_w}\alpha_1(w)\in\C\ell_w$.
(b) The vertex lies in $\Pi$ if and only if $\Pi^*=[(c,\gamma)]$ lies on the line spanned by $(0,\ell_w)$ and $(-1,\alpha_1(w))$. For all $w$ this forces $c\ne0$, since $\gamma\in\C\ell_w$ for all $w$ implies $\gamma=0$; with $c=-1$ it reads $\alpha_1(w)|_{H_w}=\gamma|_{H_w}$. Without hypothesis, the order-$r^2$ terms of \eqref{eq:rig-basic}, with $\alpha_{f_w}$ in place of $g_w\ell_w$, give $\alpha_1(w)(u)=-\ell_w(\pa_uC_2)=-\pa_ua+B(u,k)$ and $\pa_{\bar u}a=L(k,\bar u)$ for $C_2=az+k$. If $\alpha_1|_{H_w}=\gamma|_{H_w}$, then $a+\gamma$ and $k$ satisfy \eqref{eq:rig-system}, so $a=-\gamma$ and $k=0$ as in the proof above; the converse is immediate.
\end{proof}

\begin{proof}[Proof of Theorem~\textup{\ref{thm:projective}}]
Translate $p$ to $0$. By Proposition~\ref{prop:pencil}, $C_2=-\gamma(z)z$ and $\Pi=\{\gamma=1\}$; put $A(z)=z/(1+\gamma(z))$. The map $A^{-1}(w)=w/(1-\gamma(w))=w+\gamma(w)w+O(|w|^3)$ sends $\Pi$ to infinity; since $\Pi\cap\ol M=\emptyset$, $M'=A^{-1}(M)$ is a bounded domain of circular type with smooth boundary, center $0$ and indicatrix $I$. Projective maps preserve leaves, dual hyperplanes and pencils, so the dual hyperplanes of the leaves of $M'$ through $0$ form pencils, and the quadratic part of $A^{-1}\circ\Psi_0$ is $C_2+\gamma(z)z=0$. By Proposition~\ref{prop:pencil}, $\alpha'_1|_{H_w}=0$ and then $\alpha'_{f}(\zeta)|_{H_w}=0$: the dual hyperplanes are parallel. Theorem~\ref{thm:affine} gives $M'=I$.
\end{proof}

We now apply these results to linear retraction systems. Let $M$ satisfy (Hp1)--(Hp3), fix a linear retraction system with developing map $G$, and let $p$ be a center. Consider:

\smallskip
\noindent\textbf{(C$_p$)} \emph{there is a hyperplane $\Pi$ with $\Pi\cap G(\ol M)=\emptyset$ such that for every leaf $f$ through $p$ the hyperplanes through $G(f(\zeta))$ tangent to $dG(\ker\alpha_f(\zeta))$ meet $\Pi$ in one and the same $(n-2)$-plane.}
\smallskip

\noindent By Proposition~\ref{prop:develop}(b) these hyperplanes contain the images of the fibers. Condition (C$_p$) concerns the given system: by Example~\ref{ex:shear} and Theorem~\ref{thm:projective}, the ball carries systems for which it fails at every point.

\begin{corollary}\label{cor:circ}
\begin{enumerate}[label=\textup{(\alph*)}]
\item \textup{(C$_p$)} holds if and only if $G(M)=A(I')$ for a complete circular strongly convex domain $I'$ and a projective map $A$ with $A(0)=G(p)$. Then $M\cong I_p$.
\item $M$ is biholomorphic to a complete circular strongly convex domain if and only if some linear retraction system on $M$ satisfies \textup{(C$_p$)} at some center $p$.
\end{enumerate}
\end{corollary}

\begin{proof}
(a) If (C$_p$) holds, $D=G(M)$ is strongly linearly convex (Theorem~\ref{thm:main}); since $dG$ maps $\ker\alpha^M_f$ to $\ker\alpha^D_{G\circ f}$, $D$ satisfies the hypotheses of Theorem~\ref{thm:projective} at $G(p)$, and its indicatrix there is a linear image of $I_p$, strongly convex by (Hp2). Conversely, let $G(M)=A(I')$. The left inverses $\rho_f\circ G^{-1}$ have affine fibers, contained in the dual hyperplanes (Lemma~\ref{lem:leftinv-diff}), so they are Lempert's left inverses of $G(M)$. For $I'$ the dual hyperplanes of the leaves through $0$ are parallel, and $A$ maps them to pencils with vertices in $A(\text{hyperplane at infinity})$, which misses $G(\ol M)$.
(b) Given $\Phi:M\to I'$, it extends to the closures (Proposition~\ref{prop:circ-identity}), and the pull-back of Lempert's system of $I'$ satisfies (C$_p$) at $p=\Phi^{-1}(0)$. The converse is (a).
\end{proof}

\begin{corollary}\label{cor:ball}
\begin{enumerate}[label=\textup{(\alph*)}]
\item If \textup{(C$_p$)} and \textup{(C$_q$)} hold at two distinct centers, then $M$ is biholomorphic to the ball and $G(M)$ is an ellipsoid. If $G(M)$ is an ellipsoid, \textup{(C$_p$)} holds at every $p$, with $\Pi$ the polar hyperplane of $G(p)$.
\item $M$ is biholomorphic to the ball if and only if some linear retraction system satisfies \textup{(C$_p$)} at two distinct centers, equivalently at every point.
\end{enumerate}
\end{corollary}

\begin{proof}
(a) Corollary~\ref{cor:circ} gives biholomorphisms $\Phi_p:M\to I^p$, $\Phi_q:M\to I^q$ onto complete circular strongly convex domains with $\Phi_p(p)=0=\Phi_q(q)$. The rest is the argument of \cite[Corollary~3.7]{AP92}. The maps $R_t=\Phi_q^{-1}\circ e^{it}\circ\Phi_q$ are automorphisms of $M$ fixing $q$, and $\Phi_q(R_t(p))=e^{it}\Phi_q(p)\ne\Phi_q(p)$ for $t\notin2\pi\mathbb Z$, since $\Phi_q(p)\ne0$. Hence $\Phi_p\circ R_t\circ\Phi_p^{-1}$ moves the origin of $I^p$. By \cite{BKU78} the orbit of $0$ is $I^p\cap V$ for a non-zero complex subspace $V$; hence $\mathrm{Aut}(I^p)$ is not compact, and $I^p\cong\B^n$ by the theorem of Wong and Rosay \cite{Won77,Ros79}. A bounded circular domain biholomorphic to the ball is linearly equivalent to it \cite{BKU78}, so $I^p$ is an ellipsoid and $G(M)=A(I^p)$ is a bounded projective image of the ball, hence an ellipsoid, since $\mathrm{PU}(n,1)$ is transitive on the hyperplanes missing $\ol{\B^n}$. For the converse, the system's image is Lempert's system of the ellipsoid; for the ball, the dual hyperplanes of the leaf $L\cap\B^n$ are tangent to $\pa\B^n$ along $L\cap\pa\B^n$ and contain the polar of $L$, and for leaves through a point these polars lie in its polar hyperplane.
(b) Pull back Lempert's system of the ball and use (a).
\end{proof}

\section{Manifolds of circular type: what extends and what remains open}\label{sec:manifolds}
In this section we show that our results extend to manifolds of circular type, and we discuss some questions that remain open. Let $X$ be a complex manifold of dimension $n\ge2$ and $M\Subset X$ a manifold of circular type, i.e.\ a strongly pseudoconvex domain with smooth boundary having at least one center. Definition~\ref{def:center} makes sense in local coordinates, and so do (Hp1), (Hp2) and (Hp3); in (L3), $\dist$ is the distance of a Riemannian metric on $X$, and by Lemma~\ref{lem:bilip} its choice only affects the constants $c_f$.

\subsection{What extends}
Facts \ref{F:green}--\ref{F:kob} are proved for manifolds of circular type \cite{Pat85,PS10,PS20}. In $\C^n$, Fefferman's theorem is used only in the necessity parts, through Lemma~\ref{lem:invariance} and the proof in \S\ref{sec:proof}: Lempert's exhaustions and left inverses of a realization are pulled back to $M$, and this requires the realization to extend smoothly to $\ol M$. For manifolds of circular type this extension is given by Proposition~\ref{prop:circ-identity}, whose proof uses only the interior geometry and the circular representations.

\begin{theorem}\label{thm:manifolds}
Let $M\Subset X$ be a manifold of circular type. Then $M$ is biholomorphic to a smoothly bounded strongly linearly convex domain of $\C^n$ if and only if $M$ satisfies \textup{(Hp1)}, \textup{(Hp2)} and \textup{(Hp3)}. Theorem~\textup{\ref{thm:onecenter}} holds for $M$ as stated, and every such biholomorphism extends to a $C^\infty$ diffeomorphism of the closures.
\end{theorem}
\begin{proof}
\emph{Sufficiency.} The proofs of the sufficiency parts in \S\S\ref{sec:system}--\ref{sec:proof} are local, or use only $\ol M$, the leaves and the developing map, with boundaries taken in $X$ and $\dist$ the Riemannian distance. Proposition~\ref{prop:develop} uses that $\ol M$ is simply connected, which holds since $\ol M$ is diffeomorphic to a closed ball by \ref{F:leaves}. Proposition~\ref{prop:criterion} gives an embedding $G$ of $\ol M$, smooth up to the boundary, with $G(M)=D$.

\emph{Necessity.} Let $F:M\to D$ be a realization and $p$ a center of $M$. By Proposition~\ref{prop:circ-identity}, $F$ extends to a $C^\infty$ diffeomorphism of $\ol M$ onto $\ol D$. This replaces Fefferman's theorem in Lemma~\ref{lem:invariance} and in the necessity parts of \S\ref{sec:proof} and of Theorem~\ref{thm:onecenter}, whose proofs then apply verbatim. The last assertion is Proposition~\ref{prop:circ-identity}.
\end{proof}

On a manifold, a linear retraction system produces a holomorphic immersion of $\ol M$ into $\C\Pro^n$. The existence of such an immersion is necessary for realizability and not known to follow from (Hp1) and (Hp2); here it is absorbed into (Hp3).

\subsection{What remains open}
\begin{enumerate}[leftmargin=*]
\item By Theorem~\ref{thm:main}, the question whether (Hp1) and (Hp2) imply realizability is equivalent to: \emph{under \textup{(Hp1)} and \textup{(Hp2)}, does $M$ admit a linear retraction system?} It splits into:
\begin{itemize}
\item \emph{coherence}: find left inverses of the discs of $\F$ whose fibers are flat in one projective structure and which peak quadratically. By Proposition~\ref{prop:mean}, (Hp2) supplies the corresponding positivity on average along each leaf, for any left inverse; the problem is to obtain it pointwise and coherently. A concrete intermediate problem is to construct left inverses near individual leaves with this pointwise property, together with local projective transition maps between overlapping neighbourhoods of leaves, and to identify the obstruction to their compatibility on triple overlaps;
\item \emph{complex Hadamard}: under (Hp1) and (Hp2), an immersion with $\beta_G<1$ satisfies (L4). The proof of Proposition~\ref{prop:criterion} separates two cases: a first collision at an interior radius, where two sheets of the image of a level set $S_p(r)$ are externally tangent, and a contact of two points of $\pa M$. A first step would be a criterion excluding the interior collision, verifiable on the fibers, with the boundary contact treated separately.
\end{itemize}
\item By Example~\ref{ex:shear}, the system is not determined by the Kobayashi geometry. It would be of interest to find natural conditions selecting a system, for instance extremality of the fibers for a variational problem, that are necessary.
\item No condition shared by all strongly linearly convex domains characterizes those biholomorphic to strongly convex ones \cite{PZ12}. An invariant sensitive to the real second fundamental form is needed. For strongly convex realizations Hadamard's theorem makes (L4) unnecessary, but the coherence problem remains.
\item A metric version is the following. Is a bounded strongly pseudoconvex domain with smooth boundary realizable if and only if it satisfies (Hp1), (Hp2) and $\gamma_M=\kob_M$ (or $c_M=k_M$)? Necessity holds by Lempert's theorem. By Proposition~\ref{prop:cara} and Remark~\ref{rem:cara}, sufficiency amounts to finding, among the Carath\'eodory extremal functions, a selection satisfying (L1)--(L4): the coherence and complex Hadamard problems above, with the additional information that left inverses exist.
\item Suppose that the dual hyperplanes of every leaf form a pencil, the vertex depending on the leaf, as for the ball. Is $M$ biholomorphic to the ball? By Proposition~\ref{prop:pencil} and Corollary~\ref{cor:ball}, it suffices that at two centers $p$ the quadratic part of the circular representation be projective, $C_2^{(p)}(z)=-\gamma_p(z)z$. At a single center the pencil condition determines the higher terms from $C_2^{(p)}$ only up to finitely many conditions at each weight, so the relations between different centers, through the leaves that join them, must be used.
\item Whether (Hp1) implies (Hp2), and whether (Hp1) implies $\gamma_M=\kob_M$ (equivalently, by Proposition~\ref{prop:cara}, the existence of left inverses of all discs of $\F$), are open.
\end{enumerate}

\subsection*{Declaration on the use of AI}
Claude (Anthropic) was used to assist with the exposition and \LaTeX\ typesetting, for bibliographic searches, and to draft and check arguments in the proofs. The author takes full responsibility for the content of the paper, in particular for the mathematical ideas and arguments, which build on his insights and earlier work on the subject.

\end{document}